\documentclass{article}
\usepackage[utf8]{inputenc}
\usepackage{soul}
\usepackage{amsmath,amsthm,amsfonts,amssymb,bm,tikz-cd,mathrsfs}
\usepackage{ulem}
\usepackage{blindtext}
\usepackage{titlesec}
\usepackage{enumerate}
\usepackage{hyperref}
\usepackage{authblk}

\DeclareRobustCommand{\paperref}[2]{\hyperref[#2]{#1~\ref*{#2}}}

\newtheorem{theorem}{Theorem}
\newtheorem{conjecture}{Conjecture}
\newtheorem{definition}{Definition}
\newtheorem{remark}{Remark}
\newtheorem{lemma}{Lemma}

\newtheorem{proposition}{Proposition}

\title{Dynamical Mordell-Lang Conjecture for Endomorphisms of $\mathbb G_m\times \mathbb A^1$}

\author{
   Han Hu
}

\date{}

\begin{document}
\maketitle

\def\aa{\mathbb A^2}
\def\ga{\mathbb G_m\times \mathbb A^1}
\def\c{\mathbb C}
\def \qb{\overline {\mathbb Q}}
\def \q{\mathbb Q}
\def \pp{\mathbb P^1\times \mathbb P^1}
\def \fb{f_\bullet}
\def \vi{V_\infty}
\def \oks{\mathcal O_{K,S}}
\def \mc{\mathcal C}
\def \w{W(\mathfrak X)}
\def \cc{C(\mathfrak X)}
\def\ns {\operatorname{NS}}
\def\ord{\operatorname{ord}}
\def \pst{\pi^*}
\def \psh{\pi^\sharp}
\def\ll{L^2(\mathfrak X)}
\def \wf{W(\mathfrak X_F)}
\def \ccf{C(\mathfrak X_F)}
\def\llf {L^2(\mathfrak X_F)}

\begin{abstract}
    In this paper, we prove the dynamical Mordell-Lang conjecture for endomorphisms of $\ga$ defined over $\c$.
\end{abstract}
 \tableofcontents

\section{Introduction}
\subsection{Known progress on the Dynamical Mordell-Lang conjecture}
This paper concerns Dynamical Mordell-Lang conjecture (abbreviate it by DML) proposed by Ghioca and Tucker in \cite{4}.

\begin{conjecture}[DML]
    For any projective variety $X$ over $\mathbb C$, any subvariety $X'\subset X$, any closed point $P\in X$, and any rational map $f:X\dashrightarrow X$, the set 
    \[
    \{n\in \mathbb N: f^n(P)\in X'\}
    \]
    is a finite union of arithmetic progressions. 
\end{conjecture}

Here, by an ``arithmetic progression" we mean a set of the form $\{a+bn:n\in \mathbb N\}$ for some $a,b\in \mathbb N$. We remark that a single number is also an arithmetic progression (corresponding to $b=0$).

We recall several known cases of the dynamical Mordell--Lang conjecture.

\begin{theorem}\label{xie}
    The DML conjecture is true in the following cases:
\begin{enumerate}[(1)]
    \item  (Bell, Ghioca and Tucker, \cite[Theorem 1.3]{1}) The map $f$ is an étale endomorphism.
    \item (Xie, \cite{2} and \cite[Theorem 3.2]{6}) The map $f$ is an endomorphism of $\mathbb{A}^2$ defined over $\c$.
    \item  (Ghioca and Xie, \cite[Theorem 1.2]{3}) The map $f$ is a skew-linear map on $\mathbb{P}^1 \times \mathbb{A}^l$ taking form
$$
(x, y) \mapsto(g(x), A(x) y)
$$
where $g$ is an endomorphism of $\mathbb{P}^1$ of degree $\geq 2$ and $A(x)$ is a matrix in $M_{l \times l}(k(x))$.
    \item (Zhang, \cite[Theorem 1.1]{23}) The map $f=f_1\times\cdots\times f_n$ is a split endomorphism of $C_1\times\cdots\times C_n$, where each $C_i$ is an irreducible curve over $\c$ and $f_i$ is an endomorphism of $C_i$.
    \item (Mishra, \cite[Theorem 1.3]{24}) The map $f$ is any endomorphism of a finite product of smooth projective connected curves over $\c$.
    \item (Xie, Yang and Zheng, \cite[Theorem 1.1]{25}) The map $f=g\times h$ is a split endomorphism of $X\times Y$ over $\qb$, where $X$ is an affine curve, $Y$ is a projective curve, and $g$ and $h$ are endomorphisms of $X$ and $Y$, respectively.
\end{enumerate}
\end{theorem}

We mention that result in \cite{2} proves the case that $f\in \operatorname{End}(\mathbb A^2_{\qb})$, and the part relying on $\qb$ mainly uses height theory and Lang's theorem for constraining branches of a curve at infinity. Then \hyperlink{cite.6}{Theorem 3.2} of \cite{6} generalized this result to $\mathbb A^2_\mathbb C$ by using Moriwaki height and a generalized version of Lang's theorem on finitely generated field.

\subsection{Main theorem and outline of the proof}
The main result of this paper is to prove DML conjecture for endomorphisms of $\ga$ defined over $\mathbb C$.

\begin{theorem}
    Suppose $f$ is an endomorphism of $\ga$ defined over $\mathbb C$, and $P\in \ga(\c)$, then for any subvariety $V$ of $\ga$, the set $\{n:f^n(P)\in V\}$ is a finite union of arithmetic progressions.
\end{theorem}

Our proof is related to $\mathbb A^2_{\overline {\mathbb Q}}$ case in \cite{2}, which uses mainly height theory, Siegel's theorem  and the most important part--- dynamics of valuation tree on $\mathbb P^2\setminus \mathbb A^2$ developed by Favre and Jonsson (see \cite{7,8,9,10}). We mention two important ideas (in different cases) in that paper. The first one is that he developed formulas about intersection number of curves and curve valuations, and by a concrete calculation of local intersection of curves bounded by the global intersection number he forced the curve to be preperiodic by analysing the dynamics of valuation tree. Second, he developed Weil divisor and Cartier divisor to connect intersection number of exceptional divisors and valuations,  and using harmonic theory on valuation trees to build divisors and sections divided by equations of $f^n(C)$.

Our proof also refers to these methods, thus concerns compactifications of $\ga$ and develop theory of valuation trees on the boundary. But there are some hard points. 

First, in our case endomorphisms do not behave well on $\mathbb P^2\setminus\ga$, but we found $\pp$ is better since endomorphisms of $\ga$ naturally keeps the fibration of $\pp\to \mathbb P^1,\quad (x,y)\to x$, we then develop dynamics of three valuation trees given by three lines in $\pp\setminus \ga$.  

Second, in our case there are two linearly equivalent divisors $x=0$ and $x=\infty$ at boundary, so while calculating intersection number of divisors or curves we always have to calculate local intersection numbers rather than global one, and while developing theory of Weil and Cartier divisors we cannot use linear-equivalent class, but the divisor itself. 

Besides, in the valuation tree defined by $x=0$, the order given by comparing valuations on global sections and local stalks are different, and has different importance, not as the $\mathbb A^2$ case, in which they are the same. By this reason, we treat two orders separately, and harmonic theory on valuation trees developed by Xie (\cite{12}) cannot be carried here since the order he used do not behave well in dynamics. Thus we do not develop harmonic theory but construct the divisor and sections technically by using Riemann-Roch theorem and Serre-duality for surfaces.

Now we give an outline of the proof.

We shall prove the equivalent form (2) in the following proposition.
\begin{proposition}[{\cite[\hyperlink{cite.5}{Proposition 4.2}]{5}}]
    Suppose $X$ is a smooth surface, and $f:X\dashrightarrow X$ is a rational self-map. The following are equivalent:
\begin{enumerate}[(1)]
   \item  DML conjecture is true for the pair $(X,f)$.
    \item For any curve $C$, if there's a closed point $P\in X$ such that the orbit $O_f(P):=\{f^n(P)\}_n$ is well-defined, and $C\cap O_f(P)$ is infinite, then $C$ is preperiodic.
\end{enumerate}
\end{proposition}

As $\mathbb A^2$ case has been solved, we only need to consider those $f$ endomorphisms of $\ga$ which do not extend to endomorphisms of $\mathbb A^2$, and it must have the form $f=(\lambda x^m,\frac{g(x,y)}{x^u})$ for some $\lambda \in \c^\times$, $m,u>0$, and $g\in \c[x,y]$ coprime with $x$. Denote 
$$g=\sum_{i=0}^d a_i(x)y^i$$
with $a_d\neq 0$. Suppose $P=(x_0,y_0)$, and $C\subset \ga$ is a curve satisfying $O_f(P)\cap C$ is infinite, we need to prove that $C$ is preperiodic.

Fix a finitely generated field $K\subset \c$ such that $f,P,C$ are defined over $K$. Now for any $k\ge 0$, denote $P^k=f^k(P)=(x_k,y_k)$, and suppose the subsequence $\{P_{k_i}\}_i\subset O_f(P)$ lies on $C$. 

Now we replace $C$ by its closure in $\pp$, and denote $F=\{x=0\}$, $L_1=\{x=\infty\}$ and $L_2=\{y=\infty\}$. By Siegel's theorem for finitely generated fields, we can prove $ C$ has two branches $C_1,C_2$ on $\pp\setminus \ga$, with $C_1$ lying on $F$ and $C_2$ lies on $L_1$ (see \paperref{Theorem}{geometry of target curve}). If $f^n(C)$ is a vertical or horizontal line for all $n>0$, then we can easily show $C$ is preperiodic. So by changing $C$ by $f^n(C)$ for some $n$, we can assume $C$ is not vertical or horizontal, and up to changing coordinates $x\to x^{-1}$ we can assume that $C_1$ lies on $Q=[1,0,1,0]=F\cap L_2$. 

The valuations of the ring $\mathbb C[x^{-1},x,y]$ satisfying $v(x)=1$ (resp. $v(x)=-1$), thus supported on $F$ (resp. $L_1$) forms a tree which is similar to the valuative tree considered in \cite{7}. We denote it by $V$ (resp. V'), and $f$ acts on these two trees by $\fb v:=m^{-1}v\circ f$. Denote $v_1\in V$ (resp. $v_2\in V'$) the curve valuation determined by $C_1$ (resp. $C_2$), and the orbit of which is the most important object we investigate.

We argue with different cases.

1. $d>m$. Firstly, if $\fb ^nv_1\to v_{L_2}$, then we can find a place $v$ of $K$ such that $|x_{k_i}|_v\to 0$, and the growth of $\log |y_{k_i}|_v$ is $O(d^{k_i})$, but of $-\log |x_{k_i}|_v$ is $O(m^{k_i})$ when $m>1$, and $O(k)$ when $m=1$), which is much less than the former, hence contradicts the algebraicity of $C$ at $Q$. 

If $\fb^nv_1\not\to v_{L_2}$, then by symmetry we may assume $\fb^nv_2\not\to v_{L_2}$ also, then we consider the filled Julia sets 
$$J(f):=\{v\in V:\fb^nv\not\to v_{L_2}\},\quad J'(f):=\{v\in V':\fb^nv\not\to v_{L_2}\},$$
and show it has the following property: (see \paperref{Proposition}{>0 proposition})
\begin{proposition}
    We can find finitely many functions $h_1,\cdots,h_s\in K[x,x^{-1},y]$, such that for any $v\in J(f)$ and $v'\in J'(f)$, there exists $h_i$ satisfying $v(h_i)>0$ and $v'(h_i)>0$.
\end{proposition}
Then for any $n>0$, there exists a $h_{i_n}$ satisfying $v^1_{f^n(C)}(h_{i_n})>0$ and $v^2_{f^n(C)}(h_{i_n})>0$ where $v^1_{f^n(C)}\in V$ and $v^2_{f^n(C)}\in V'$ are two curve valuations corresponding to the two branches of $f^n(C)$ at infinity. Then we can easily deduce the equation of $f^n(C)$ must divides one of $h_i$, but as the factors of all $h_i$ are finite, $C$ must be preperiodic.

2. If $d<m$, we show $f$ extends to an endomorphism of $\mathbb A^2$, thus reduce to case in \cite{2}. We sketch the process as follows.  Note that $v_{L_2}$ is a  repelling fixed point for $\fb$, for $n$ large enough, the quasi-monomial (actually divisorial) valuation $v_n$ at $Q$ with respect to local parameters $x$ and $\frac{1}{y}$ satisfying $v_n(x)=1$ and $v_n(\frac{1}{y})=n$ satisfies $\fb^n(\frac{1}{y})<n$. Then we do the following process. First, blow up $F\cap L_2$ to get an exceptional divisor $E_1$ and contract $F$, and then each time blow up $E_k\cap L_2$ to get the exceptional divisor $E_{k+1}$ and contract $E_k$, until we get $E_n$ and contract $E_{n-1}$. Note $E_n$ is the underlying divisor for $v_n$. As $\fb^n(\frac{1}{y})<n$, and $\fb$ is order-preserving, we can show $f$ maps $E_n$ to a point in $E_n\setminus (L_2\cup I(f))$, thus $f$ extends to an endomorphism of $(E_n\setminus L_2)\cup \ga\simeq \mathbb A^2$, hence reduce the problem to $\mathbb A^2$ case.

3.If $m=d$ but $v_x(a_d)-u\ge0$, we can still show $f$ extends to an endomorphism of $\mathbb A^2$. We discuss two cases. 

First, if $v_x(a_d)-u>0$, then $v_{L_2}$ is still a repelling fixed point, and we can discuss the same as $d<m$ case.

If $v_x(a_d)-u=0$, then we can find a $n>0$ such that $v_n$ defined in the $d<m$ case is a fixed point, thus $f$ maps $E_n$ to itself. As $\fb$ is order-preserving, We can show $I(f)\cap (E_n\setminus L_2)$, thus $f$ extends to an endomorphism of $(E_n\setminus L_2)\cup \ga\simeq \mathbb A^2$, and we reduce to $\mathbb A^2$ case.

4. If $m=d$ and $v_x(a_d)-u<0$, we give a similar argument as $d>m$ case. 

First, if $\fb^nv_1\to v_{L_2}$, then we can still find a place $v$ of $K$ such that after replacing $\{k_i\}$ by a subseries, $P_{k_i}\to Q$ under the topology induced by $v$. In this case the growth of $\log |y_{k_i}|_v$ is $O(kd^k)$, but of $-\log |x_{k_i}|_v$ is $O(d^k)$ when $m>1$, and $O(k)$ when $m=1$, which is much less than the former, and we get a contradiction by the algebraicity of $C $ at $Q$.

Second, if $\fb^nv_1\not\to v_{L_2}$, then by using skewness defined by Favre (see \cite{7}) to calculate local intersection of formal curves, we can show there are $n_1>n_2$ such that $(f^{n_1}C_1\cdot f^{n_2}C_1)>(f^{n_1}C\cdot f^{n_2}C)$, thus get a contradiction.

\subsection{Structure of this paper}
We organize the paper as three parts. In \paperref{Section}{Preliminaries}, we give some preparations for the proof, which includes basic results about DML property, valuation theory,  Siegel's theorem on finitely generated field, and Moriwaki height. In \paperref{Section}{proof over qb} we prove the DML conjecture for endomorphisms of $(\ga)_{\c}$ in different cases.

\subsection{Use of AI}

The original version of this paper was completed before
October 2025 without the use of AI. In December 2026,
we used ChatGPT to review the manuscript and identified
a gap in the proof of \paperref{Proposition}{common function proposition}. We subsequently
revised the proof with the assistance of ChatGPT.
The author takes full responsibility for the mathematical
content of this paper.

\subsection{Acknowledgements}
I am sincerely grateful to Prof. Xie for advising this interesting and manageable problem, and giving me many useful suggestions. 

\section{Preliminaries}\label{Preliminaries}
In this paper, let $\c$ be the field of complex numbers. We assume all varieties, endomorphisms and closed points are defined over $\c$. Besides, varieties are reduced, separated and of finite type schemes defined over $\c$.

\subsection{DML property}
In this section we recall some basic results about DML property. For details we refer to \cite[\hyperlink{cite.2}{Section 7}]{2}.

\begin{definition}
Let $X$ be a smooth surface defined over $\c$, and $f: X \dashrightarrow X$ be a rational endomorphism. We say that the pair $(X, f)$ satisfies the DML property for a curve $C$ if for any closed point $P \in X$ such that $f^n(P) \notin I(f)$ for all $n \geq 0$, the set $\left\{n \in \mathbb{N} \mid f^n(P) \in C\right\}$ is a union of at most finitely many arithmetic progressions.

We say that the pair $(X, f)$ satisfies the DML property if it satisfies the DML property for all curves $C$ in $X$.
\end{definition}

By {\cite[\hyperlink{cite.2}{Proposition 7.2}]{2}}, we can easily deduce the following:

\begin{proposition}\label{equiv DML} Let $X$ be a smooth surface defined over $\c$, and $f: X \dashrightarrow X$ be a rational endomorphism. The following statements are equivalent.
    \begin{enumerate}[(1)]
        \item The pair  $(X, f)$  satisfies the DML property.
        \item For any irreducible curve $C$ on $X$ and any closed point $P \in X$ such that $f^n(P) \notin I(f)$ for all $n \geq 0$ and the set $O_f(P)\cap C$ is infinite, then $C$ is preperiodic.
        \item For any irreducible curve $C$ on $X$ and any closed point $P \in X$ such that $f^n(P) \notin I(f)$ for all $n \geq 0$ and the set $O_f(P)\cap C$ is infinite, then $C$ is periodic.
    \end{enumerate}
\end{proposition}

\begin{theorem}[{\cite[\hyperlink{cite.2}{Theorem 7.3.}]{2}}]\label{DML property}
Let $X$ be a smooth surface defined over $\c$, and $f: X \dashrightarrow X$ be a rational endomorphism, then the following properties hold.
\begin{enumerate}[(i)]
    \item For any $m \in \mathbb N_+$,  $(X, f)$ satisfies the DML property if and only if $(X, f^m)$ satisfies the DML property.
    \item Suppose $U$ is an open subset of $X$ such that the restriction $f_{\mid U}: U \rightarrow U$ is a morphism. Then $(X, f)$ satisfies the DML property, if and only if $(U, f_{\mid U})$  satisfies the DML property.
    \item Suppose $\pi: X^{\prime} \rightarrow X$ is a generic finite morphism between smooth projective surfaces, and $f: X \dashrightarrow X, f^{\prime}: X^{\prime} \dashrightarrow X^{\prime}$ are two rational maps satisfying $\pi \circ f^{\prime}=f \circ \pi$. For any curve $C$ in $X$, if the pair $\left(X^{\prime}, f^{\prime}\right)$ satisfies the DML property for $\pi^{-1}(C)$, then $(X, f)$ satisfies the DML property for C.
\end{enumerate}
\end{theorem}

Another observation is that for sufaces, if $f$ is not dominant, then DML property trivially holds as stated by the following proposition. The proof is the same as \cite[\hyperlink{cite.2}{Proposition 6.4}]{2} and we omit it.

\begin{theorem}\label{dominant}
    Let $X$ be a smooth surface defined over $\c$, and $f: X \dashrightarrow X$ be a rational endomorphism. If $f$ is not dominant, then $(X,f)$ satisfies the DML property.
\end{theorem}

\subsection{Notations for endomorphisms of $\mathbb G_m\times \mathbb A^1$}\label{notation section}

In this section we give notations for endomorphisms of $\ga$, and do some reductions to give the set of endomorphisms we finally need to consider about.

By (i) of \paperref{Theorem}{DML property}, for any endomorphism $f$ of $\mathbb G_m\times \mathbb A^1$,  we can replace $f$ by $f^2$, thus assume 
$$f=(\lambda x^m,G(x,x^{-1},y))$$
with $m>0$, $\lambda\in \c^\times$, and $G\in \c[x,x^{-1},y]$. By \paperref{Theorem}{dominant}, we can assume $f$ is dominant, thus $d:=\deg_y(g)\ge 1 $, and we write 
$$G=\sum_{i=0}^dA_i(x,x^{-1})y^i, A_i\in \c[x,x^{-1}], A_d\neq 0.$$

For any $h=t(x)/x^v\in \c[x,x^{-1}]$, where $t\in \c[x]$ satisfying $(t,x)=1$, we define $\deg_-(h)=v$, and $\deg(h)=\deg t-v$.  Let $u=\max\{\deg_-A_i\}$. By assuming $f$ not an endomorphism of $\mathbb A^2$ we can assume $u>0$. Thus we can also write 
$$f=(\lambda x^m,\frac{g(x,y)}{x^u}),$$
where $m,u\ge 1$ and $(g,x)=1$. Denote 
$$g=\sum_{i=0}^d a_i(x)y^i, a_i\in \c[x].$$

If $m> 1$, changing the coordinate $x$ by $\lambda^{\frac{-1}{m-1}}x$, we can make $\lambda=1$. 

To sum up, we only need to consider the endomorphisms in the following set:
$$
\begin{aligned}
    T:=\{&f=(\lambda x^m,\frac{g(x,y)}{x^u})\in \operatorname{End}(\ga):g\in \c[x,y], (g,x)=1,
    \\ &\deg_y(g),m,u\ge1,
     \lambda\in \c^\times, \text{and $\lambda=1$ if $m>1$.}\}
\end{aligned}
$$

Let's give a remark about coordinate transformation, which will be used in concrete calculations.
\begin{remark}\label{coordinate transformation}
    If we let $z=x^ry$ for some $r\in \mathbb Z$, then in the $(x,z)$ coordinate, we have
    $$f(x,z)=(\lambda x^m,x^{mr}\frac{g(x,x^{-r}z)}{x^u}).$$
    If $d>m$ we can let $r$ large enough to make $\deg_-(A_d)=u$.
\end{remark}

Now we introduce the dynamical degree and topological degree of an endomorphism. For any quasi-projective variety $X$ and a rational endomorphism $f:X\dashrightarrow X$, let $X'$ be a compactification of $X$ and fix an ample line bundle $L\in \operatorname{Pic }(X')$, we define the dynamical degree of $f$ to be $$\lambda_1(f):=\lim_{n\to \infty}((f^*)^n(L)\cdot L)^{1/n}.$$
This degree is well-defined and independent on the choice of $X'$ and $L$, see \cite{14},\cite{19}, \cite{20} and \cite{21} . Besides, the topological degree $\lambda_2(f)$ is defined to be the cardinality of inverse image of a general point.

For any $f=(\lambda x^m,\frac{g(x,y)}{x^u})\in T$, we can easily show that $\lambda_1(f)=\max\{m,\deg _y(g)\}$, and $\lambda_2(f)=m\cdot\deg_y(g)$.

\subsection{Valuation tree on $\pp$ and its dynamics}\label{pp valuation tree}
\subsubsection{The valuation tree for $F$}
As endomorphisms in $\ga$ keeps a fibration, $\pp$ is a natural compactification of $\ga$. In this section, we introduce the valuation tree on $\pp$ and the dynamics on it. The setting is similar to \cite[\hyperlink{cite.2}{Section 1}]{2}. Besides, for details of valuation trees we refer to \cite{7}. 

First let us give the definitions about valuations.
\begin{definition}
    For a \textbf{valuation} on $\c[x^{-1},x,y]$ we mean a function 
    $$v: \c[x^{-1},x,y] \rightarrow \mathbb{R} \cup\{\pm\infty\}$$
    satisfying $v|_{\c^\times}=0$, $v(f g)=v(f)+v(g)$ and $v(f+g) \geq \min \{v(f), v(g)\}$ for any $f,g\in \c[x^{-1},x,y]$.

    The \textbf{support} of a valuation $v$ on a compactification $X$ of $\ga$ is (by valuative criteria) the unique point $Q\in X$ satisfying $v(m_Q)\subset \mathbb R_{>0}$, where $m_Q$ is the maximal ideal of $\mathcal O_{X,Q}$.
\end{definition}

Note $\pp\setminus \ga$ consists of three lines: $F=\{0\}\times \mathbb P^1$, $L_1:=\infty\times \mathbb P^1$, and $L_2:=\mathbb P^1\times \infty$. We firstly consider valuations supported on $F$ in practice, thus denote 
$$
\widetilde V=\{v:\text{$v$ is a valuation on $\c[x^{-1},x,y]$, satisfying $v(x)>0$}\}.
$$
If we normalize it by $v(x)=1$, then it becomes a compact space
$$
V=\{v\in \widetilde V,v(x)=1\}.$$
We give the partial order $\gamma_1$ on $V$ as $v\le w$ if and only if $v(h)\le w(h)$ for all $h\in \c[x^{-1},x,y]$, then $V$ naturally has a tree structure, roughly speaking, for any two different elements $v,w\in V$, $\max \{t\in V: t\leq v, t\leq w\}$ contains exactly  one element $v\wedge w$, and if $v\leq w$ then $[v,w]:=\{t\in V:v\leq t \leq w\}$ is isomorphic to $[0,1]$ as a poset. Besides, for any $v,w\in V$, there is a unique segment $[v,w]:=\{u\in V:u\leq v \text{ or } u\leq w \}$ connecting them. The topology on $\widetilde V$ is the weakest topology such that for any $f\in \c[x^{-1},x,y]$, $v\mapsto v(f)$ is continuous, and $V$ admits the subset topology.

\begin{remark}
    We remark that $V$ is isomorphic to $\mathbb A_{\mathbb C(x)}^{1,an}$, via the inclusion $\c[x,x^{-1},y]\subset \c(x)[y]$. For $\mathbb A_{\mathbb C(x)}^{1,an}$, the valuation on $\c (x)$ is $\ord_x$, and the order is clearly the same on both trees. 
\end{remark}

Besides, the elements in $V$ can be classified into 4 types: divisorial valuation, irrational valuation, curve valuation and infinitely-singular valuation, to introduce these valuations, we need to consider compactifications of $\ga$.

\begin{definition}
We define $\mathcal C$ to be the set of compactifications of $\ga$ that dominate $\pp$ (means $\forall X\in \mathcal C$ admits a birational morphism $\pi:X\to \pp$, which is an isomorphism on $\ga$). For any $X\in \mc$, we call irreducible components of $X\setminus \ga$ \textbf{primes}, and for each prime $E\subset X$, we call the image of $E$ in $\pp$ the \textbf{support} of $E$ (thus either be a point or an irreducible component in $\pp\setminus \ga$).
\end{definition}

\paragraph{Divisorial valuations} For any $X\in \mc$ and any prime $E\subset X$ supported on $F$, let $b_E:=\operatorname{ord}_E(x)$, and we define $$v_E=b_E^{-1}\ord_E\in V.$$
Such valuations are called divisorial valuations.

\paragraph{Irrational valuations} Consider any two primes $E$ and $E^{\prime}$ of some $X \in \mathcal{C}$ intersecting at a point $T$. There exists a local coordinate $(z, w)$ at $T$ such that $E=\{z=0\}$ and $E^{\prime}=\{w=0\}$. To any pair $(s, t) \in\left(\mathbb{R}_{+}\right)^2$, we attach the valuation $v'$ defined on the ring $\mathcal O_T$ of holomorphic germs at $T$ by $$v'\left(\sum a_{i j} z^i w^j\right)=\min \{s i+\left.t j : a_{i j} \neq 0\right\}.$$
Observe that it does not depend on the choice of coordinates. By first extending $v'$ to the common fraction field $\c(x, y)$ of $\mathcal O_T$ and $\c[x^{-1},x, y]$, then restricting it to $\c[x^{-1},x, y]$, we obtain a valuation in $\tilde V$, and let $v=v'(x)^{-1}v'\in V$ be the normalized valuation, then $v$ is called quasimonomial valuation. It is divisorial if and only if either $t=0$ or the ratio $s / t$ is a rational number. When $s/t$ is irrational, we call $v$ an irrational valuation.

\paragraph{Curve valuations}  For any $T\in F$, consider the completed stalk $\widehat {\mathcal O}_{T}$. Any prime ideal of height $1$ in $\widehat {\mathcal O}_{T,\pp}$ is called formal curves centered at $T$, and for any such formal curve $s$, denote by $v_s$ the valuation defined by 
$$
\forall P\in \c[x^{-1},x,y],\ 
v_s(P):=\ord _\infty(x|_s)^{-1}\operatorname{ord}_{\infty}\left(\left.P\right|_s\right).$$
Then $v_s \in V$ and we call it a curve valuation.

\paragraph{Infinitely singular valuations} Let $h$ be a formal series of the form $h(z)=\sum_{k=0}^{\infty} a_k z^{\beta_k}$ with $a_k \in k^*$ and $\{\beta\}_k$ an increasing sequence of rational numbers with unbounded denominators. Then we define a valuation $v$ by
$$\forall P\in \c[x^{-1},x,y],\ 
v(P):=- \operatorname{ord}_{x=\infty} P\left(x, h\left(x^{-1}\right)\right)$$
defines a valuation in $V$, and we call it an infinitely singular valuation.

Note that $v_F=v_x$ (the discrete valuation with parameter $x$), and the curve valuation $v_{L_2}$ defined by the formal curve $L_2$ at $L_2\cap F$ is the unique minimal element of $V$.

For any point $v\in V$, we can classify other points by their directions: for any $w_1,w_2\in V$, we define $w_1\sim w_2$ if and only if $v\notin [w_1,w_2]$. Elements in $T(v):=V/\sim$ are called tangent vectors of $v$. Curve and infinitely singular valuations are maximal points, hence have only one tangent vector; divisorial valuations have infinitely many tangent vectors which are in bijection to points on this divisor; irrational valuations have only two tangent vectors. For details, see \cite{7}.

For any $v\in V$ and $f\in T$, we can define a valuation $f_*v$ by $f_*v(h)=v(h\circ f)$ for all $h\in \c[x^{-1},x,y]$. Denote $f=(\lambda x^m,\frac{g(x,y)}{x^u})$, then $f_*v(x)=m$, thus we can define 
$$\fb:V\to V, v\mapsto m^{-1}f_*v.$$
This map is continuous, $\gamma_1$ order-preserving and keeps the tree structure. Note $v_{L_2}$ is totally invariant under $\fb$, and the dynamics around it is the most important thing we will analyse, and the following remark will be used many times.

\begin{remark}\label{valuation remark}
    For any $M>0$, denote $V_M=\{v\in V: v(y)<-M\}$, then for any  $v\in V_u$,  
$$\fb v(y)=\frac{v_x( a_d)-u+dv(y)}{m}$$
(as $v(A_dy^d)=v_x(a_d)-u+dv(y)<v(A_iy^i)$ for any $i\neq d$).
\end{remark}

In the last, we prove a lemma that will be used frequently.

\begin{lemma}\label{fixed point lemma}
    If there exists a divisorial valuation $v\in V$ satisfying  $\fb v\ge v$, then DML property holds for $f$.
\end{lemma}
\begin{proof}
Suppose $v=v_E$ for some exceptional divisor $E$, and suppose $f$ maps $E$ onto another exceptional divisor $T$ on some compactification of $\ga$. Then we consider the following process. First blowing up the support of $E$ on $\pp$ to get an exceptional divisor $E_1$, and contract $F$, since after the blowing-up $F$ has self-intersection number $-1$, we get a nonsingular surface $X_1$. Then for any $i\ge 1$, if $E_i\neq E$, then we blow up the support of $E$ again to get an exceptional divisor $E_{i+1}$ and contract $E_i$ to get a nonsingular surface $X_{i+1}$, and we stop if $E_i=E$. Thus there exists $n\ge 1$ such that $E_n=E$, and we get $X_n$. As the directions determined by $E\setminus L_2$ correspond to valuations larger than $v$, and $\fb$ is order-preserving and $\fb v\ge v$, thus no divisorial valuations supported on $E\setminus L_2$ can be mapped to $E$, thus $(E\setminus L_2)\cap I(f_{X_n})=\emptyset$.

If $\fb v>v$, we see $v_T$ must support on $E\setminus L_2$.  Thus $f_{X_n}$ restricts to an endomorphism of $(\ga) \cup (E\setminus L_2)\simeq \mathbb A^2$, and we have turned our problem into $\mathbb A^2$ case.

If $\fb v=v$, then $E$ is fixed by $f$. As $\fb$ is order preserving, and $E\setminus L_2$ corresponds to exactly directions of valuations larger than $v$, we see $f(E\setminus L_2)\subset E\setminus L_2$. Thus $f_{X_n}$ restricts to an endomorphism of $(\ga) \cup (E\setminus L_2)\simeq \mathbb A^2$ again. 
\end{proof}
We can use the above lemma to prove the following lemma, which reduce our problem to the case $\fb$ has no divisorial or irrational fixed point.
\begin{lemma}\label{irrational fixed point lemma}
    If $v\in V$ is an irrational valuation fixed by $\fb$, and $v_{L_2}$ is attracting, then DML property holds for $f$.
\end{lemma}

\begin{proof}
We may assume $(v_{L_2},v)$ contains no other irrational fixed points, otherwise replace $v$ by the minimal irrational fixed point in $(v_{L_2},v)$ (if such a point does not exist then there exitst a series of fixed irrational valuations converging to a fixed divisorial valuation (then we are done by the above lemma) or $v_{L_2}$ (which is impossible since it is attracting)).

By \cite[\hyperlink{cite.18}{Section 3}]{18}, we see there exists a blowing-up $X$ of $\pp$ such that $f$ extends to a morphism $X\to \pp$, and satisfying for any two intersecting exceptional divisors $E_1,E_2$ on $X$ coming from blowing up infinitely near points on $F$, $f$ is monomial at $E_1\cap E_2$ with respect to local equation of $E_1$ and $E_2$. Furthermore, we can find such $E_1$ and $E_2$ satisfying $v\in [v_{E_1},v_{E_2}]$, and by blowing-up more points and rearranging the subscrips we may assume $v_{E_1}<v<v_{E_2}$. As $f$ is monomial at $E_1\cap E_2$, say $f(z,w)=(z^aw^b,z^cw^d)$ where $z$ and $w$ are local equations for $E_1$ and $E_2$ respectively. For any $t>0$, if we denote $v_{t}$ the quasi-monomial valuation determined by $E_1$ and $E_2$ satisfying $v_{t}(z):v_{t}(w)=t$, then we have $\fb v_{t}=v_{\frac{at+b}{ct+d}}$. Thus $\fb$ is locally a Mobius map on a neighbourhood of $v$. We give the following lemma, whose proof is left to the reader.

\begin{lemma}
    Set $M(t)=\frac{a t+b}{c t+d}$ where $a, b, c, d \in \mathbf{N}, a d \neq b c$. Suppose $M\left(t_{\star}\right)=t_{\star}$ with $t_{\star}>0$. Then either $M \circ M \equiv \mathrm{id}$, or $t_{\star}$ is locally attracting i.e. $\left|M^{\prime}\left(t_{\star}\right)\right|<1$.
\end{lemma} 

As $\fb$ is order-preserving, we see: if $\fb^2=\mathrm{id}$ on a neighbourhood of $v$, then we must have $\fb=id$ in such a neighbourhood, which contradicts the fact that $[v_{L_2},v)$ has no other irrational fixed points. Thus we imply there is an attracting neighbourhood of $v$. 

As $\fb$ is order-preserving, we see $\fb$ restricts to $[v_{L_2},v]$, and on this segment, both $v_{L_2}$ and $v$ are attracting fixed points. Thus there must be a fixed point $u\in (v_{L_2},v)$, which is not irrational by assumption. Hence $u$ is a divisorial fixed point, and we conclude by \paperref{Lemma}{fixed point lemma}.

\end{proof}

\subsubsection{The valuation tree for $L_1$}
As by changing coordinates $x\to x^{-1}$, $F$ is mapped to  $L_1$, we see the valuation tree supported on $L_1$ is the same as $V$. But as sometimes we need to consider both trees, we still give the notations below.

Let
$$
V':=\{v:\text{$v$ is a valuation on $\c[x^{-1},x,y]$, satisfying $v(x)=-1$}\}.
$$
It has a natural partial ordering: $v\leq w$ if and only if $v(G)\leq w(G)$ for all $G\in \c[x^{-1},x,y]$, under which $V'$ is a valuation tree, with four kinds of valuations mentioned before. Besides, we give it the weak topology.

We can still define $\fb v:=\frac{f_*v}{m}$ as before, where $f_*v(G):=v(G\circ f)$ for any $G\in \c[x^{-1},x,y]$. By abusing the notation, we still denote the curve valuation of $L_2$ at $L_2\cap L_1$ by $v_{L_2}$, and this is still the unique minimal element in $V'$ and is totally invariant by $\fb$.

\subsubsection{The valuation tree for $L_2$}
Likely, we can also consider the valuation tree for $L_2$. Let
$$
V_{L_2}:=\{v:\text{$v$ is a valuation on $\c[x^{-1},x,y]$, satisfying $v(y)=-1$}\}.
$$
We give the partial order on $V$ as $v\le w$ if and only if $v(h)\le w(h)$ for all $h\in \c[x,y]$, then $V$ naturally has a tree structure also. Besides, $V_{L_2}$ still have four kinds of valuations the same as $V$ (only need to notice in this case we take the normalization making $v(y)=-1$ for all $v\in V_{L_2}$). For any divisorial valuations $v_E\in V_{L_2}$, we denote $b_E=\ord_E(\frac{1}{y})$, which is a positive integer.

In practice, rather than consider the whole tree, we only need to consider the following subtree:
$$
V'':=\{v\in V_{L_2}:\text{$v$ is supported on }L_2\setminus\{[1,0,1,0],[0,1,1,0]\}\}.
$$
\subsection{Skewness on $V$ and related results}
In this section, we first introduce a new order on $V$.
\begin{definition}
    We define an order $\gamma_2$ on $V$ as follows.
    \begin{itemize}
    \item $v_F\leq v$ for all $v\in V$.
        \item For any two valuations $v,w\in V$ different from $v_F$, and denote their support by $P_v$, $P_w$. We define $v\leq w$ if and only if $P_v=P_w$ and $v(h)\leq w(h)$ for all $h\in \hat{\mathcal O}_{P_v}$.
    \end{itemize}
\end{definition}
 
Under $\gamma_2$, $V$ is again a valuation tree, and for any $v,w\in V$, we denote the unique element in $\max \{t\in V: t\leq v, t\leq w\}$ by $v\wedge'w$.

As in \cite[\hyperlink{cite.7}{Definition 3.64}]{7}, we can then define the skewness in $V$ which gives a parameterization.
\begin{definition}\label{skew}
For any valuation $v\in V$ which is not $v_F$, denote its support on $v_F$ by $Q$, then $v_x=v_F$ extends naturally to a valuation on the completed stalk $\hat {\mathcal O}_Q$. We define the skewness of $v$ by $\alpha (v):=\sup _{\phi\in  \hat {\mathcal O}_Q}\frac{v(\phi)}{m_x(\phi)}$, where $m_x(\phi):=\dim \hat {\mathcal O}_Q/(x,\phi)$.
\end{definition}

By \cite[\hyperlink{cite.7}{Theorem 3.26, Proposition 3.65, Corollary 3.66}]{7}, we have:
\begin{proposition}
    The skewness $\alpha$ gives a strictly increasing parameterization: $V\to [0,+\infty]$, with value $0$ at $v_F$, continuous on any segment in $V$. Besides, it satisfies:
    \begin{enumerate}
        \item if $v$ is divisorial, then $\alpha(v)\in \mathbb Q$.
        \item if $v$ is irrational, then $\alpha(v)\in \mathbb R\setminus \mathbb Q$.
        \item if $v$ is a curve valuation, then $\alpha(v)=+\infty$.
        \item if $v$ is an infinitely singular valuation, then $\alpha(v)\in (0,+\infty]$.
    \end{enumerate}
\end{proposition}

By \cite[\hyperlink{cite.7}{Proposition 3.25}]{7}, we can easily deduce the following:
\begin{proposition}\label{subharmonic lemma}
    For any valuation $\nu \in {V}\setminus v_F$, denote its support on $F$ by $P$. Then for any irreducible $\phi \in \hat {\mathfrak{m}}_P$ we have
$$
\nu(\phi)=\alpha\left(\nu \wedge' \nu_\phi\right) m_x(\phi),
$$
where $v_\phi$ is the curve valuation at $P$ defined by $\phi=0$, and $m_x$ as defined in \paperref{Definition}{skew}
\end{proposition}
Using above, we can prove the following result.

\begin{proposition}\label{skew prop}
For any $g\in \c[x,x^{-1},y]$, denote the branches of $g=0$ on $F$ by $C_1,\cdots,C_n$ and $m_i:=(C_i.F)$, $d:=\deg_y(g)$. Let $v_i$ be the curve valuation defined by $C_i$. Then for any $v\in V$, we have
$$
v(g)=\ord_x(g)+\sum_i m_i\alpha(v\wedge' v_i)-d\alpha (v\wedge' v_{L_2}).
$$
\end{proposition}

\begin{proof}
Replacing $g$ by $x^{-\ord_x{g}}g$, we only need to prove 
$$v(g)=\sum_{i=1}^n m_i\alpha(v\wedge' v_i)-d\alpha (v\wedge' v_{L_2})$$
under the assumption $g\in \c[x,y]$, and $(g,x)=1$. We then discuss different cases.

If $v=v_F$, both sides of the above equation are $0$.

If $v\neq v_F$ and is supported at $P\in F$. After rearranging we may assume $C_1,\cdots,C_l$ are supported on $P$, and $C_{l+1},\cdots,C_n$ are not supported on $P$. Denote the local equation of $C_i$ by $\phi_i\in \hat{\mathcal O}_P$ for $i\leq l$.

If $P= F\cap L_2$, then $\tilde g:=\frac{g(x,y)}{y^d}\in \mathcal O_P$, and we see $\tilde g=\phi\prod_{i=1}^{l}\phi_i$ for some $\phi\in \hat{\mathcal O}_P^\times$. Thus by \paperref{Proposition}{subharmonic lemma}, we have 
$$
\begin{aligned}
    v(g)&=v(\tilde g)+dv(y)=\sum_{i=1}^lv(\phi_i)-dv(\frac{1}{y})\\
    &=\sum_{i=1}^l m_i\alpha(v\wedge' v_i)-d\alpha (v\wedge' v_{L_2})\\
    &=\sum_{i=1}^n m_i\alpha(v\wedge' v_i)-d\alpha (v\wedge' v_{L_2}).
\end{aligned}
$$
The last equation is given by noticing when $i>l$, $\alpha(v\wedge' v_i)=0$.

If $P\in F\setminus L_2$, then $g\in \mathcal O_P$, and we can write $g=\phi\prod_{i=1}^{l}\phi_i$ for some $\phi\in \hat{\mathcal O}_P^\times$ as before. Thus by \paperref{Proposition}{subharmonic lemma},
we have 
$$
\begin{aligned}
    v(g)&=\sum_{i=1}^lv(\phi_i)-dv(\frac{1}{y})\\
    &=\sum_{i=1}^l m_i\alpha(v\wedge' v_i)\\
    &=\sum_{i=1}^n m_i\alpha(v\wedge' v_i)-d\alpha (v\wedge' v_{L_2}).
\end{aligned}
$$
For the last equation, only need to notice when $i>l$, $\alpha(v\wedge' v_i)=0$, and $\alpha (v\wedge' v_{L_2})=0$.
\end{proof}

Last, we record a useful proposition for calculating intersection number of formal curves.

\begin{proposition}\cite[\hyperlink{cite.7}{Lemma 3.69}]{7}\label{skew proposition}
    For any two formal curves $C_1$ and $C_2$ supported on $F$ and different from $F$, denote $m_i=(C_i.F)$, and $v_i$ the curve valuations defined by $C_i$. We have
    $$
    (C_1.C_2)=\alpha (v_1\wedge'v_2)m_1m_2.
    $$
\end{proposition}

\subsection{Weil divisors and Cartier divisors on $\pp$}\label{total divisor}

Recall we have defined $\mathcal C$ to be the set of compactifications of $\ga$ that dominate $\pp$, and morphisms in $\mc$ are defined to be blowing-ups. For any $X\in \mc$, we call irreducible components of $X\setminus \ga$ the primes. Define $$\mathfrak X=\varprojlim_{X\in \mc} X.$$
But in this section, rather than consider this space, we consider its divisors.

For each $X\in \mc$, we denote 
$$N(X):=\bigoplus E\cdot \mathbb R,$$
where the sum is taken over irreducible components $E$ of $X\setminus \ga$. Now if $\pi:X\to Y$ is a morphism in $\mc$, then we can naturally define $\pi^*:N(Y)\to N(X)$ and $\pi_*:N(X)\to N(Y)$. Thus we define the set of Weil divisors to be 
$$
\w:=\varprojlim_{X\in \mc} N(X),
$$
where the the limit is taken with respect to push-forward between blowing-ups. We give it the projective limit topology. Concretely, a Weil divisor $\alpha \in \w$ is given by a collection of divisors $\alpha _X \in N(X)$, the incarnation of $\alpha$ on $X$, compatible under push forward.

We define $\mathcal{D}$ to be the set of all exceptional prime divisors of all $X\in \mc$ modulo the following equivalence relation: two divisors $E, E^{\prime}$ on $X_1$ and $X_2$ are equivalent if the induced birational map $X_1\to X_2$ sends $E$ onto $E^{\prime}$.

Then for any $\alpha\in \w$, and any $E\in D$ and the blowing-up $\pi: X\to X^-$ defining it (which means we blow up a point on $X^-$ to get $E$), we define $\ord_E(\alpha)$ to be the coefficient of $E$ in $\alpha_X-\pi^*\alpha_{X^-}$. Then we get a bijection: 
\begin{equation}\label{bijection of weil divisor}
    \begin{aligned}
    \w&\to N(\pp)\oplus \prod_\mathcal D \mathbb R\\
    \alpha&\mapsto (\alpha_{\pp},(\ord_E(\alpha)E)_{E\in \mathcal D}),
\end{aligned}
\end{equation}

A divisor $\alpha \in N(X)$ for a fixed $X$ defines a Weil divisor whose incarnation in any compactification $X^{\prime}$ dominating $X$ is the pullback of $\alpha$ to $X^{\prime}$. Such a Weil divisor is called a Cartier divisor, and we say it is determined in $X$. Formally, the set of Cartier divisors is 
$$\cc:=\varinjlim_{X\in \mc} N(X).$$
By restricting the \paperref{bijection}{bijection of weil divisor} to Cartier divisors, we get a bijection 
$$\cc\to N(\pp)\oplus \bigoplus_{\mathcal D} \mathbb R.$$

For any $X\in \mc$, the intersection pairing on $N(X)$ gives a pairing $\cc\times \w\to \mathbb R$. In particular, we have an bilinear form on $\cc$. The bijection $\cc\to N(\pp)\oplus \mathbb R^{\oplus (\mathcal D)}$ gives an orthogonal decomposition of $\cc$.

We then introduce $L^2$-divisors, but we need the following lemma first.
\begin{lemma}\label{decreasing intersection}
    For any $\alpha=(\alpha_X)_{X\in \mc}\in \w$, the self-intersection $(\alpha_X^2)$ is decreasing with respect to $X$.
\end{lemma}
\begin{proof}
   For any point-blowing up $\pi:X\to Y$, we have 
   $$\alpha_X=\pi^*\alpha_{Y}+ \ord_E(\alpha)E,$$
   where $E$ is the exceptional divisor. Thus 
   $$(\alpha_X^2)=(\alpha_{Y}^2)-\ord_E(\alpha)^2\leq (\alpha_Y^2).$$
\end{proof}

Now we define 
$$L^2(\mathfrak X)=\{\alpha=(\alpha_X)\in \w: \lim_X (\alpha_X^2)>-\infty \}.$$
By the proof of above lemma, we see that the intersection pairing on $\cc$ naturally extends to $\ll$.

For any endomorphism $f$ of $\ga$, we define the push forward and pull back operators $f_*:\w\to \w$ and $f^*:\cc\to \cc$ as follows. For any $E\in \w$ and any $X\in \mc$, we can find $X'\in \mc$ such that $f$ extends to a morphism $X'\to X$, and we define the incarnation of $f_*(E)$ at $X$ to be $f_*(E_{X'})$. Besides, for any $E\in \cc$, we can assume $F$ is defined over $Y\in \mc$, then we can find $Y'\in \mc$ such that $f $ extends to an endomorphism $f:Y'\to Y$, and define $f^*(E)$ to be the Cartier divisor defined by $f^*(E_Y)$.

\subsection{Constraints on the geometry of the target curve}

First let's introduce Siegel's theorem over finitely generated fields. 

\begin{theorem}[Siegel's Theorem]\label{Siegel} Let $R$ be a finitely generated ring over $\mathbb Z$, and $K$ be its fraction field. Let $C$ be a curve over $K$ and $g \in K(C)$ be a nonconstant rational function on $C$. If either $C$ is not rational or $g$ has at least three distinct poles, then the set $\left\{P \in C(K) \mid g(P) \in R\right\}$ is finite.
\end{theorem} 
\begin{proof}
    See the proof of \hyperlink{cite.6}{Theorem 3.2} in \cite{6}.
\end{proof}

For any irreducible curve $C\subset \ga$ and any compactification $X$ of $\ga$, consider its closure $\bar C$ in $X$. For any point $Q\in \bar C\setminus C$, the defining ideal $I_C$ of $C$ at $Q$ splits into prime ideals in the completed local ring $\widehat {\mathcal O_Q}$, and each such prime is called a branch at infinity. (As $X\setminus\ga$ is the divisor at infinity.) Notice that branches at infinity are invariant under blowing up points in $X\setminus \ga$, hence for any compactification $X$ of $\ga$, the branches at infinity of a fixed curve $C$ are the same. Besides, by blowing up singular points in $C\cap (X\setminus \ga)$, we can find a compactification $X'$ such that branches of $C$ at infinity lie in different points.

We have the following constraints on the curve when it intersects an orbit at infinitely many times.

\begin{theorem}\label{geometry of target curve}
For any $f=(\lambda x^m,\frac{g(x,y)}{x^u})\in T$, any irreducible curve $C\subset \ga$ and any $P=(x,y)\in \ga(\c)$.If $C\cap O_f(P)$ is infinite, then there exists a sequence of rational curves $\left\{C_i\right\}_{i \in \mathbb{Z}}$ with at most two branches at infinity such that
\begin{enumerate}[(i)]
    \item $C^0=C$;
    \item $f\left(C^i\right)=C^{i+1}$;
    \item for all $i \in \mathbb{Z}$, the set $\left\{n \geq 0 \mid f^n(P) \in C^i\right\}$ is infinite.
\end{enumerate}
\end{theorem}

\begin{proof}
We can pick a finitely generated subring $R\subset \c$ such that $f$ and $P$ are defined over $R$ and $\lambda$, $x$ are invertible in $R$. Thus for any $n>0$, $f^n(P)$ is a $R$-point, with $x$-coordinate invertible in $R$, hence $C$ contains infinitely many $R$-points, with $x$-coordinate invertible in $R$.

Let $X$ be a compactification of $\ga$ such that branches at infinity of $C$ lie in different points. We can find $a,b,c\in \mathbb Z$ such that all points in $C\cap X\setminus(\ga)$ are poles of $g=ax^{-1}+bx+cy$. Moreover, for any $Q\in C\cap O_f(P)$, $g(Q)\in R$, thus \paperref{Theorem}{Siegel} tells us C is rational, and $g$ has at most two poles, thus $C$ has at most two branches at infinity.

For $i \geq 0$, we just set $C^i:=f^i(C)$. For $j \leq-1$, we construct this sequence by induction. If we have $C^i$ for some $i \leq 0$ such that the set $\left\{n \geq 0 \mid f^n(P) \in C^i\right\}$ is infinite. Then the set $\left\{n \geq 0 \mid f^n(P) \in f^{-1}\left(C^i\right)\right\}$ is infinite. There exists an irreducible component $C^{i-1}$ of $f^{-1}\left(C^i\right)$ such that the set $\left\{n \geq 0 \mid f^n(P) \in C^{i-1}\right\}$ is infinite. By the above argument, $C^{i-1}$ is rational, has at most two branches at infinity and satisfies $f\left(C^{i-1}\right)=C^i$.
\end{proof}

As $i \rightarrow-\infty$, the number of branches of $C^i$ is increasing but bounded by two. Hence there exists $N \leq 0$ such that for all $i \leq N$, the number of branches of $C^i$ are the same. So we have the following
\begin{remark}\label{curve remark}
    By replacing $C$ by $C^j$ for some $j \leq 0$, we may suppose that for all $j \leq 0$, number of places of $C^j$ at infinity are the same number $s \in\{1,2\}$.
\end{remark}

\subsection{Moriwaki height on $\mathbb P^n$}
For the details of this section we refer to \cite{16}.

Suppose $K$ is a finitely generated field, with transcendence degree $d$ over $\mathbb Q$. We can find a big polarization $\overline B=(B;\overline H_1,\cdots,\overline H_d)$, which means $B$ is a normal projective arithmetic variety whose function field is $K$, and $H_i$s are nef and big $C^\infty$-hermitian line bundles on $B$. We define the Moriwaki height on $\mathbb P^n$ to be 
$$
\begin{aligned}
h_{\bar{B}}(\left[\phi_0, \ldots, \phi_n\right])=&\sum_{\Gamma} \max _i\left\{-\operatorname{ord}_{\Gamma}\left(\phi_i\right)\right\} \widehat{\operatorname{deg}}\left(\widehat{c}_1\left(\left.\bar{H}_1\right|_{\Gamma}\right) \cdots \widehat{c}_1\left(\left.\bar{H}_d\right|_{\Gamma}\right)\right)  \\
& +\int_{B(\mathbb{C})} \log \left(\max _i\left\{\left|\phi_i\right|\right\}\right) c_1\left(\bar{H}_1\right) \wedge \cdots \wedge c_1\left(\bar{H}_d\right),
\end{aligned}
$$
where $\Gamma$ runs through all prime divisors of $B$.

By \hyperlink{cite.16}{Theorem 4.3} of \cite{16} and as $\overline B$ is big, this height satisfies Northcott property.

\section{Proof of the main theorem}\label{proof over qb}

In this section, we prove the following theorem:
\begin{theorem}\label{DML qb}
Suppose $f$ is an endomorphism of $(\ga)_{\c}$, then DML conjecture holds for $f$.    
\end{theorem}

\subsection{Preparations}\label{preparations}

We first give the notations as follows: Suppose $f\in T$ ($T$ is defined in \paperref{Section}{notation section}) is an endomorphism of $(\ga)_{\c}$. Write $f=(\lambda x^m,\frac{g(x,y)}{x^u})$, where $(g,x)=1$, $d:=\deg_y(g),m,u\ge1$, $\lambda\in {\c}^\times$, and $\lambda=1$ if $m>1$. Denote $g=\sum_{i=0}^da_i(x)y^i$, and write $A_i=\frac{a_i(x)}{x^u}$.

Suppose $P=(x_0,y_0)\in \ga(\c)$. For any $k\ge 0$, denote $P_k=f^k(P)=(x_k,y_k)$. When $m>1$, we have $\lambda=1$, thus 
$$x_k=x_0^{m^k}\text{ and } y_{k+1}=\frac{g(x_0^{m^k},y_k)}{x_0^{um^k}}.$$
When $m=1$, 
$$x_k=\lambda^kx_0 \text{ and } y_{k+1}=\frac{g(\lambda^kx_0, y_k)} {\lambda^kx_0}.$$ 

Now suppose $C$ is an algebraic curve on $\ga$ such that $C\cap O_f(P)$ is infinite. By \paperref{Proposition}{equiv DML}, we will need to prove $C$ is preperiodic.

We can find a subseries $\{k_i\}_{i\ge 0}$ such that $\{P_{k_i}\}_{i\ge 0}\subset C$.  Then there exists a finitely generated subring $R\subset \c$ such that $f$ and $P$ are defined over $R$ and $\lambda$, $x_0$ are invertible in $R$. Note that $P_k$ are all $R$-points with $x_k$ invertible. Denote $K$ the fraction field of $R$, which is a finitely generated field. By \paperref{Theorem}{geometry of target curve} and \paperref{Remark}{curve remark}, we get a series of rational curves $\{C^j\}_{j\in \mathbb Z}$ satisfying $C^0=C$ and for $j\leq 0$, all $C^j$ have the same number $s=1$ or $2$ branches at infinity. Note we can freely replace $C$ by any $C^j$ ($j\in \mathbb Z$), since their periodicity are equivalent.

If $C$ is of the form $x=a$ ($a\in \c$), since $C\cap O_f(P)$ is infinite, we can easily deduce $a$ is periodic for $\lambda x^m$, thus $C$ is periodic. Hence in the following we will assume all $C^j$ ($j\in \mathbb Z$) are not verticle lines.

We put $\ga$ into $\pp$, and replace $C^j$s by their closures. As all $C^j$ are not verticle, we see $C^j\cap F\neq \emptyset$ and $C^j\cap L_1\neq \emptyset$, thus we see all $C^j$ has two branches at infinity, with one on $F$ (denoted by $C^j_1$) and another on $L_1$ (denoted by $C^j_2$). 

Besides, we can assume there exists $C^j$ which is not a horizontal line. Otherwise, all $C^j$ are of the form $y=b_j$. The rational map induced on $\mathbb P^1\times \mathbb P^1$ by $f$ is
   $$
   [x_1,x_2,x_3,x_4]\mapsto [\lambda x_1^m,x_2^m,g(\frac{x_1}{x_2},\frac{x_3}{x_4})x_2^{\max\{u,\deg_x(g)\}}x_4^d,x_1^ux_2^{\max\{0,\deg_x(g)-u\}}x_4^d].
   $$
Thus $f$ contracts $F$ and $L_1$ to $[0,1,1,0]$ and $[1,0,1,0]$ respectively. If $(C^j\cap F)\not\subset I(f)$ for some $j$, then $C^{j+1}=f(C^j)$ passes through $[0,1,1,0]$, hence not horizontal and contradicts to the assumption. Thus we may assume $(C^j\cap F)\subset I(f)$ for all $j$, but as $I(f)$ is finite, $b_j$ has only finitely many choices, thus $C$ is preperiodic.

So in the following we may assume all $C^j$ are not verticle, with two branches $C^j_1$ and $C^j_2$ at infinity (the first on $F$ and the second on $L_1$), and $C=C^0$ is not horizontal. Thus $C$ must pass through either $[0,1,1,0]$ or $[1,0,1,0]$. Denote the curve valuation of $C^j_1$ and $C^j_2$ by $v^j_1\in V$ and $v^j_2\in V'$.  For brevity, denote $C_i:=C^0_i$ and $v_i:=v^j_i$ for $i=1,2$.

\subsection{$d>m$ case}

\subsubsection{Reductions by height arguments}\label{reductions by height arguments}

Define $h$ the Moriwaki height on $\mathbb P^1$, by definition is that for any $t\in K$,
$$\begin{aligned}
h(t):=h([t,1])=&\sum_{\Gamma} \max\left\{-\operatorname{ord}_{\Gamma}\left(t\right),0\right\} \widehat{\operatorname{deg}}\left(\widehat{c}_1\left(\left.\bar{H}_1\right|_{\Gamma}\right) \cdots \widehat{c}_1\left(\left.\bar{H}_d\right|_{\Gamma}\right)\right)  \\
& +\int_{B(\mathbb{C})} \max\{\log \left(|t|\right) ,0\}c_1\left(\bar{H}_1\right) \wedge \cdots \wedge c_1\left(\bar{H}_d\right).
\end{aligned}$$

We first prove the following:
\begin{lemma}\label{height lemma}
    If $\ord_x(a_d)=0$, and $C$ passes through $Q:=[0,1,1,0]$, then DML property holds.
\end{lemma}
\begin{proof}
First we may assume $x_0$ is not preperiodic under $\lambda x^m$ (otherwise DML property is trivial), hence $h(x_k)\to \infty$. Thus there exists a place $v$ of $K$ such that $|x_k|_v\to 0$ (just pick a place such that $|\lambda|_v<1$ when $m=1$, and $|x_0|_v<1$ when $m>1$). As $C\cap F=Q$, we see $P_{k_i}\to Q$, thus $|y_{k_i}|_v\to \infty$.

Now we calculate heights to prove $|C\cap O_f(P)|<\infty$, thus conclude the proof.

We first treat the $m>1$ case, thus  assume $\lambda=1$. We have
$$
h_1(f^k(P))=m^kh(x_0),
$$
where $h$ is the Moriwaki height on $K$. We have assumed $x_0$ is not preperiodic under $x^m$, thus $h(x_0)\neq 0$, and $h_1(f^k(P))=O(m^k)$.
Let $z_k=\frac{y_k}{x_k^{\frac{u}{d-m}}}$, then we have:
   $$
   z_{k+1}=z_k^d\left(a_d(x_k)+\sum_{i=0}^{d-1}\frac{a_i(x_k)}{y_k^{d-i}}\right)
   $$
   As $a_d(0)\neq 0$, there exists a $\delta,M'>0$ such that: for $k>M'$ large enough, $|a_d(x_k)|_v>\delta$ and $|x_k|_v<1$.  Besides, there exists $M>1$ such that $|a_i(x_k)|_v<M$ for all $i$ and $k$, and exists a $N$ such that when $i\ge N$, $|y_{k_i}|_v>\max\{1,\frac{2dM}{\delta}\}$. Thus when $k_i>M'$, we have
   $$
   \left|a_d(x_{k_i})+\sum_{i=0}^{d-1}\frac{a_i(x_{k_i})}{y_{k_i}^{d-i}}\right|_v>\delta-\frac{dM}{|y_{k_i}|_v}>\frac{\delta}{2}.
   $$
   Hence $|z_{k_i+1}|_v>\frac{\delta}{2}|z_{k_i}|_v^d$. To iterate further, we observe that $$|y_{k_i+1}|_v=|z_{k_i+1}|_v|x_{k_i+1}^{\frac{u}{d-m}}|_v>\frac{\delta}{2}\frac{|y_{k_i}|_v^d}{|x_{k_i}|_v^u}>|y_{k_i}|_v>\max\{1,\frac{2dM}{\delta}\},$$
   thus we can inductively imply $|y_k|_v>\max\{1,\frac{2dM}{\delta}\}$ for all $k\ge k_i$,  hence $|z_{k+1}|_v>\frac{\delta}{2}|z_{k}|_v^d$ for all $k\ge k_i$. We see $\log|z_{k+1}|_v>d\log|z_k|_v+c$ for some $c\in \mathbb R$, thus there's a $s>0$ satisfying $\log|z_k|_v>sd^k$ for all $k>k_i$, which is equivalent to:
   $$
   \log|y_k|_v>m^k\cdot\left(\frac{u}{d-m}\log|x|_v\right)+sd^k=O(d^k).
   $$
   Thus $\lim _{i\to \infty}|y_{k_i}|_v|x_{k_i}|^n_v\to \infty$ ( $\forall n\in \mathbb Z$), which contradicts the algebraicity of $C$ at $Q=[0,1,1,0]$.

Now we treat the $m=1$ case. We may assume $\lambda$ is not a root of unity. Note that for $k$ large enough, there are $a>0$ and $b\in \mathbb R$ such that  
   $$
   h_1(f^k(P))= h(\lambda^k x_0)=ak+b.
   $$
   By the same argument as before, we may assume there's a place $v$ of $K$ and a series $\{k_i\}$ such that $|y_{k_i}|_v\to \infty$ as $i\to \infty$, and $P_{k_i}\to Q=[0,1,1,0]$ in the topology induced by $|\cdot |_v$. Thus $|\lambda|_v<1$.

   As $a_d(0)\neq 0$, there exists $\delta, M'>0$  such that: when $k>M'$, $|a_d(x_k)|_v>\delta$.  Besides, there exists $M>1$ such that $|a_i(x_k)|_v<M$ for all $i$ and $k$, and exists a $N>0$ such that if $i\ge N$, $|y_{k_i}|_v>\max\{1,\frac{2|x_0|_v^u}{\delta},\frac{2dM}{\delta}\}$. Thus when $k_i>M'$, we have
$$
   \begin{aligned}
       |y_{k_i+1}|&=|y_{k_i}|^d_v\left|\frac{a_d(x_{k_i})+\sum_{i\leq d-1}a_i(x_{k_i})y_{k_i}^{i-d}}{{\lambda^{k_i}x_0^u}}\right|_v
       \\&>\frac{|y_{k_i}|^d_v}{|\lambda|^{k_i}_v|x_0|_v^u}(\delta-\frac{\delta}{2})=\frac{|y_{k_i}|^d_v}{|\lambda|^{k_i}_v|x_0|_v^u}\cdot \frac{\delta}{2}
       \\&>|y_{k_i}|^d_v\frac{\delta}{2|x_0|_v^u}
   \end{aligned}
   $$
To iterate further, only need to notice that
$$
|y_{k_i+1}|>|y_{k_i}|^d_v\frac{\delta}{2|x_0|_v^u}>|y_{k_i}|_v>\max\{1,\frac{2|x_0|_v^u}{\delta},\frac{2dM}{\delta}\}.
$$
Thus we see for all $k>k_i$, $|y_{k_i+1}|>|y_{k_i}|^d_v\frac{\delta}{2|x_0|_v^u}$, hence there exists $s>0$ such that $\log |y_{k}|_v>sd^k$ for all $k>k_i$. Thus $\lim _{i\to \infty}|y_{k_i}|_v|x_{k_i}|^n_v\to \infty \ (\forall n\in \mathbb Z)$, which contradicts the algebraicity of $C$ at $Q=[0,1,1,0]$.

\end{proof}

\begin{lemma}\label{convergent lemma}
    If $\fb^n v_1\to v_{L_2}$ as $n\to \infty$, then DML property holds.
\end{lemma}
\begin{proof}
Replacing $C$ by $f^n(C)$ for $n$ large enough, we may assume $C$ passes through $Q=[0,1,1,0]$. We give the following claim.

\textbf{Claim}: For any $r\in \mathbb N_+$,  we can find $N'>0$ such that for all $n>N'$, in the coordinate $(x,y'=x^ry)$ on $\ga\subset \pp$, $f^n(C)$ still passes through $[0,1,1,0]$. 

Assuming the claim, then by \paperref{Remark}{coordinate transformation}, we can choose $r>0$ large enough such that if we replace $y$ by $x^ry$, then $v_x(a_d)=0$ in the new coordinates, and we conclude the proof by \paperref{Lemma}{height lemma}.

Now we prove the claim. We first blow up the point $F\cap L_2$ to get an exceptional divisor $E_1$, then the self-intersection number of $F$ (we identify all lines with their strict transformations) becomes $-1$. Thus we can contract $F$ to get a nonsingular surface $X_1$. Now inductively, for any $n\ge 1$, we first blow up $E_n\cap L_2$ to get an exceptional divisor $E_{n+1}$, then we contract $E_n$ to get the new nonsingular surface $X_{n+1}$ (as the self-intersection number of $E_n$ on $X_n$ is $-1$). Then $E_n$ corresponds to the divisorial valuation $v_n\in I$ satisfying $v_n(y)=-n$, and in $X_n$, $E_n$ and $L_2$ give the coordinates $(x,y'=x^ny)$.

As $\fb^n v_1\to v_{L_2}$, we see $\fb^n v_1(y)\to -\infty$.  For any $r\in \mathbb N_+$, we can find a $N'>0$ such that for all $n>N'$, $\fb ^nv_1(y)< -r-1=v_{r+1}(y)$, which means $\fb ^nv_1\wedge v_{r+1}<v_{r+1}$, thus in $X_r$, $f^n(C_1)$ lies on the image of $E_{r+1}$, which is $E_r\cap L_2$. As $E_r$ and $L_2$ give the coordinates $(x,y'=x^ry)$, we conclude the proof.
\end{proof}

We now conclude the final reduction we need. By \paperref{Remark}{coordinate transformation}, we can choose $r>0$ large enough such that if we replace $y$ by $x^ry$, then $v_x(a_d)=0$ in the new coordinates. By \paperref{Lemma}{height lemma}, we may assume $C^j_1$ does not lie on $Q=[0,1,1,0]$ for all $j$. But as $C^j$ has two branches at infinity, we see $C^j_2$ must lie on $[1,0,1,0]$. Replacing $x$ by $x^{-1}$, we may assume $C^j_1$ lies on $Q=[0,1,1,0]$, and $C^j_2$ lies on $L_1\setminus L_2$. By \paperref{Lemma}{convergent lemma}, we may assume $\fb^nv^j_1$ does not converge to $v_{L_2}$. Thus give the following remark.

\begin{remark}\label{reduction remark}
In $d>m$ case, we only need to prove DML property under the following assumptions.
\begin{itemize}
    \item For all $j\in \mathbb Z$, $C^j_2$ lies on $L_1\setminus L_2$ (hence $\fb^n v^j_2\not\to v_{L_2}$).
    \item For all $j\in \mathbb Z$, $C^j_1$ lies on $Q=[0,1,1,0]$, and $\fb ^nv^j_1$ does not converge to $v_{L_2}$. 
\end{itemize}
\end{remark}

\subsubsection{$\theta$ divisor and rest of the proof}

To begin the discussion, we give some notations first.

For any $E\in \mathcal D$, we define $b_E=\ord_E(x)$, thus $v_E=b_E^{-1}\ord_E$. Besides, for any $\alpha\in \w$, and any $E\in \mathcal D$ defined on some $X\in \mc$, we denote $\alpha(E)$ the coefficient of $\alpha_X$ at $E$ (Note that this is different from $\ord_E(\alpha)$ defined in \paperref{Section}{total divisor}). 

The first goal of this section is proving the following proposition.

 \begin{proposition}
    $\theta:=\lim_{n\to \infty}\frac{f^{*n}(L_2)}{d^n}$ converges, and satisfies $(\theta^2)=0$.
\end{proposition}
For the convergence, we need to show for any prime $E$ supported on $F$, $L_1$, or $L_2$, the coefficient 
$$\lim_{n\to \infty}\frac{f^{*n}(L_2))(E)}{d^n}$$
converges. We first prove it for $E$ supported on $F$ and $L_1$.

Let $g_0:=\max \{-v(y),0\}$, which is a function on $V$ with value in $[0,+\infty]$, then we see that for any prime $E$ supported on $F$, $$g_0(v_E)=b_E^{-1}(L_2)(E),$$
where $(L_2)$ is the Cartier divisor defined by $L_2$, and $(L_2)(E)$ the coefficient of $E$ in $(L_2)$. So $g_0$ can be thought of a function testing the coefficients of exceptional divisors in $(L_2)$.

Denote $f^n=(\lambda ^nx,G^{(n)})$ if $m=1$ and $f^n=(x^{m^n},G^{(n)})$ if $m>1$. For any $n\ge 0$, define 
$$f^{*n}g_0(v):=g_0(f^n_*(v))=\max\{-v(G^{(n)}),0\}.$$
We can easily see that for any $n\ge 0$, 
$$f^{*n}g_0(v_E)=b_E^{-1}f^{*n}(L_2)(E).$$
So if the function 
$$\lim_{n\to \infty}\frac{f^{*n}g_0}{d^n}$$ 
converges, then for any prime $E$ supported on $F$, 
$$\lim_{n\to \infty}\frac{f^{*n}(L_2))(E)}{d^n}$$
also converges. 

Symmetrically, let $g_0':=\max \{-v(y),0\}$ on $V'$. If the function 
$$\lim_{n\to \infty}\frac{f^{*n}g_0'}{d^n}$$ 
converges, then for any prime $E$ supported on $L_1$, 
$$\lim_{n\to \infty}\frac{f^{*n}(L_2))(E)}{d^n}$$
also converges. 

These turn out to be true.

\begin{proposition}\label{converge proposition 1}
    The function $g:=\lim_{n\to \infty}\frac{f^{*n}g_0}{d^n}$ converges, and is continuous, and so is $g':=\lim_{n\to \infty}\frac{f^{*n}g_0'}{d^n}$. In particular, for any prime $E$ supported on $F$ or $L_1$, $\lim_{n\to \infty}\frac{f^{*n}(L_2))(E)}{d^n}$ converges.
\end{proposition}
\begin{proof}
By symmetric, we only need to prove the conclusions about $g$.

Note that for any $n\ge 0$, 
$$g_n(v):=\frac{f^{*n}g_0(v)}{d^n}=\max\{-\frac{v(G^{(n)})}{d^n},0\}=\max\{-\fb^nv(y)\frac{m^n}{d^n},0\}.$$

\textbf{Convergence}:  We discuss two cases.

First, if $\fb^nv(y)$ is bounded below, then clearly $g_n(v)\to 0$ as $n\to \infty$.

If $\fb^nv(y)$ is not bounded below, then there is a $N>0$ such that $\fb^Nv(y)<\min\{\frac{u-v_x(a_d)}{d-m},-u\}$. By \paperref{Remark}{valuation remark}, we have $\fb ^{N+i}(y)$ is decreasing for $i\ge 0$, and satisfies the formula:
$$\fb^{N+i+1} v(y)=\frac{v_x( a_d)-u+d\fb^{N+i}(y)}{m}.$$
Hence 
$$g_{N+i+1}(v)=\frac{u-v_x( a_d)}{m}(\frac{m}{d})^{N+i+1}+g_{N+i}(v).$$
Thus $\lim_{n\to \infty}g_n(v)$ exists.

\textbf{Continuity}: Let 
$$\Psi(v):=(f^*g_0-dg_0)(v)=\max\{-v(G),0\}-d\max\{-v(y),0\}.$$
We claim that $\Psi(v)<u$. For this, denote $v_1,\cdots,v_s$ the curve valuations of branches of $G=0$ on $F$, and $m_1,\cdots,m_s$ the intersection multiplicity of the corresponding branches with $F$. Then by \paperref{Proposition}{skew proposition}, for any $v\in V$, we have
$$
\begin{aligned}
    \Psi(v)&=\max\{u-\sum_i\alpha(v\wedge'v_i)+d\alpha(v\wedge v_{L_2}),0\}-d\max\{\alpha(v\wedge v_{L_2}),0\}\\
&\leq \max\{u+d\alpha(v\wedge' v_{L_2}),0\}-d\alpha(v\wedge' v_{L_2})\\
&\leq u.
\end{aligned}
$$Now we claim that $\Psi$ is also bounded below on
$V\setminus\{v_{L_2}\}$.

In fact, by \paperref{Remark}{valuation remark}, we can
choose $M>u$ large enough such that for any
$v\in V_M\setminus\{v_{L_2}\}$, we have
$$
v(G)=v_x(a_d)-u+dv(y)<0.
$$
Thus
$$
\begin{aligned}
    \Psi(v)&=-v(G)+dv(y)\\
    &=u-v_x(a_d).
\end{aligned}
$$
On the other hand, for any $v\in V\setminus V_M$, we have
$$
\begin{aligned}
    \Psi(v)&=\max\{-v(G),0\}-d\max\{-v(y),0\}\\
    &\geq -d\max\{-v(y),0\}\\
    &\geq -dM.
\end{aligned}
$$
Hence we can find $C>0$ such that $|\Psi(v)|\leq C$
for all $v\in V\setminus\{v_{L_2}\}$.

For any $n\geq 0$, we have
$$
\begin{aligned}
    f^{*n}\Psi(v)
    &=\max\{-v(G^{(n+1)}),0\}
    -d\max\{-v(G^{(n)}),0\}\\
    &=m^n\Psi(\fb^nv).
\end{aligned}
$$
Thus
$$
\begin{aligned}
    |g_{n+1}(v)-g_n(v)|
    &=\frac{|f^{*n}\Psi(v)|}{d^{n+1}}\\
    &=\frac{m^n}{d^{n+1}}|\Psi(\fb^nv)|\\
    &\leq\frac{C}{d}\left(\frac{m}{d}\right)^n.
\end{aligned}
$$
As $d>m$, we see $g_n$ converges uniformly to $g$ on
$V\setminus\{v_{L_2}\}$. As $g_n$ is continuous for
all $n\geq 0$, we see $g$ is also continuous on
$V\setminus\{v_{L_2}\}$.

Besides, for any $v\in V\setminus\{v_{L_2}\}$, we have
$$
|g(v)-g_0(v)|
\leq\sum_{n=0}^{\infty}\frac{Cm^n}{d^{n+1}}
=\frac{C}{d-m}.
$$
Thus $g(v)\to+\infty$ as $v\to v_{L_2}$, hence $g$
is continuous on $V$ with values in $[0,+\infty]$.
    
\end{proof}

We want to show $\lim_{n\to \infty}\frac{f^{*n}(L_2)}{d^n}$ converges in $\w$. By the above proposition, we see its coefficients on primes supported on $F$ and $L_1$ converge. So we only need to prove its coefficients on primes supported on $L_2\setminus \{[1,0,1,0],[0,1,1,0]\}$ converge.

By the same way, for any $v\in V''$ let 
$$h_n(v):=d^{-n}\max\{-v(G^{(n)}),0\}.$$ 
Then for any divisorial valuation $v_E\in V'$, 
$$h_n(v_E)=b_E^{-1}\frac{f^{*n}(L_2)(E)}{d^n}.$$
So we only need to prove $\lim_{n\to \infty}h_n$ converges. 

\begin{proposition}\label{converge proposition 2}
    $\lim_{n\to \infty}h_n$ converges, thus for any prime $E$ supported on $L_2$, $\lim_{n\to \infty}\frac{f^{*n}(L_2)}{d^n}(E)$ converges.
\end{proposition}

\begin{proof}
For any $v\in V''$, assume it is supported on $[t,1,1,0]$ for some $t\neq 0$. Thus $v(x-t)>0$ and $v(x)=0$.

\textbf{Claim}: For any $P(x)\in K[x,x^{-1}]$, $v(P\circ f^n)$ is bounded for all $n$.

As $v(x)=0$, we may assume $P\in K[x]$. By factoring $P$, we may assume $P=x-a$ for some $a\in K$. Then if $m>1$, $$v(P\circ f^n)=v(x^{m^n}-a)$$
is a separable polynomial, then $(x-t)$ has multiplicity at most $1$, hence 
$$0\leq v(x^{m^n}-a)\leq v(x-t).$$
If $m=1$, then 
$$0\leq v(P\circ f^n)=v(\lambda ^nx-a)\leq v(x-t).$$
Thus we have proved the claim.

Back to proof of the proposition. We discuss two cases. Recall $G=\sum _{i=1}^d A_i(x)y^i$ for some $A_i\in K[x,x^{-1}]$.

First, if $-v(G^n)$ is bounded above, then clearly $h_n(v)$ converges to $0$.

Second, if $-v(G_n)$ is not bounded above, then as $v(A_i\circ f^n)$ is bounded for all $i$ and $n$ (denote a positive upper bound by $M$), we can find $N>0$ satisfying  $-v(G^{(N)})>M$. Then we have 
$$
-v(G^{(N+1)})=-v(\sum _{i=1}^d (A_i\circ f^N)(G^{(N)})^i)=-dv(G^{(N)})-v(A_d\circ f^N),
$$
as $v((A_d\circ f^N)(G^{(n)})^d)<v((A_i\circ f^N)(G^{(n)})^i)$ for all $i<d$. We see $-v(G^{(N+i)})$ is increasing for $i\ge 0$ and we have the induction formula 
$$
-v(G^{(N+i+1)})=-dv(G^{(N+i)})-v(A_d\circ f^{N+i}).
$$
The above is equivalent to
$$
h_{N+i+1}(v)=h_{N+i}(v)-d^{-N-i}v(A_d\circ f^{N+i}).
$$
As $v(A_d\circ f^{N+i})$ is bounded, we see $\lim_{i\to \infty}h_{N+i}$ converges. 
\end{proof}

By above two propositions, we conclude the following.
\begin{proposition}\label{theta proposition}
The sequence
$$
\lim_{n\to \infty}\theta_n:=\frac{1}{d^n}(f^n)^*(L_2)
$$
converges in $\w$ to some $\theta\in\ll$.
Moreover, $(\theta^2)=0$.
\end{proposition}

\begin{proof}
The convergence in $\w$ follows from
\paperref{Proposition}{converge proposition 1},
\paperref{Proposition}{converge proposition 2}
and the discussions preceding them.

It remains to prove that $\theta\in\ll$ and
$(\theta^2)=0$.

Set
$$
D:=\frac{1}{d}f^*(L_2)-L_2\in\cc.
$$
For any $n\geq 0$, we have
$$
\theta_{n+1}-\theta_n
=\frac{1}{d^n}(f^n)^*D.
$$
By the projection formula, we obtain
$$
\begin{aligned}
((\theta_{n+1}-\theta_n)^2)
&=\frac{\lambda_2(f)^n}{d^{2n}}(D^2)\\
&=\left(\frac{m}{d}\right)^n(D^2).
\end{aligned}
$$

On the other hand, since
$\deg_y G^{(n)}=d^n$, we have
$$
(\theta_n)_{\pp}=L_2+a_nF+b_nL_1
$$
for some $a_n,b_n\in\mathbb R$.
As
$$
(F^2)=(L_1^2)=(F.L_1)=0,
$$
it follows that
$$
\left((\theta_{n+1}-\theta_n)_{\pp}^2\right)=0.
$$

For any $n\geq 0$, denote
$$
c_n:=(\ord_E(\theta_n))_{E\in\mathcal D}
\in\ell^2(\mathcal D).
$$
By the orthogonal decomposition of $\cc$, we have
$$
\begin{aligned}
\|c_{n+1}-c_n\|_{\ell^2}^2
&=-((\theta_{n+1}-\theta_n)^2)\\
&=-\left(\frac{m}{d}\right)^n(D^2).
\end{aligned}
$$
In particular, $(D^2)\leq 0$.
Since $d>m$, we obtain
$$
\sum_{n=0}^{\infty}
\|c_{n+1}-c_n\|_{\ell^2}
=\frac{\sqrt{-(D^2)}}{1-\sqrt{m/d}}
<+\infty.
$$
Hence $(c_n)_{n\geq 0}$ is a Cauchy sequence in
$\ell^2(\mathcal D)$.

Since $\theta_n$ converges to $\theta$ in $\w$,
we have
$$
\ord_E(\theta_n)\to\ord_E(\theta)
$$
for every $E\in\mathcal D$.
Consequently,
$$
c_n\to c:=(\ord_E(\theta))_{E\in\mathcal D}
\quad\text{in }\ell^2(\mathcal D).
$$
In particular, $\theta\in\ll$.

Finally, we obtain
$$
\begin{aligned}
(\theta^2)
&=(\theta_{\pp}^2)-\|c\|_{\ell^2}^2\\
&=\lim_{n\to\infty}
\left(
((\theta_n)_{\pp}^2)-\|c_n\|_{\ell^2}^2
\right)\\
&=\lim_{n\to\infty}(\theta_n^2)\\
&=\lim_{n\to\infty}
\frac{\lambda_2(f)^n}{d^{2n}}(L_2^2)\\
&=0.
\end{aligned}
$$
This completes the proof.
\end{proof}

\begin{proposition}\label{theta convergent proposition}
    For any $v\in V$ satisfying $g(v)>0$, we have $\fb^n(v)\to v_{L_2}$ as $n\to \infty$. Symmetrically, for any $v\in V'$ satisfying $g(v)>0$, we have $\fb^n(v)\to v_{L_2}$ as $n\to \infty$.
\end{proposition}

\begin{proof}
Since for $n$ large enough,
$$\frac{f^{*n}g_0(v)}{d^n}=-\frac{v(G^{(n)})}{d^n}=-\fb^nv(y)\frac{m^n}{d^n},$$
we must have $\fb^nv(y)\to -\infty$ as $n\to \infty$, which is equivalent to $\fb^n(v)\to v_{L_2}$.
\end{proof}

Set 
$$W(\theta):=\{v\in V:g(v)=0\}.$$
By the above observation, $W(\theta)$ is closed. Let $S$ be the set of minimal elements of $W(\theta)$, then 
$$W(\theta)=\{v\in V: \exists u\in S \text{ satisfying }u\le v\}.$$

Symmetrically, let $W'(\theta):=\{v\in V':g'(v)=0\}$, $S'$ be the set of minimal elements of $W'(\theta)$.

\begin{proposition}\label{s=1 proposition}
    If $|S|=1$ or $|S'|=1$, then in the case of \paperref{Remark}{reduction remark},  DML property holds.
\end{proposition}
\begin{proof}
By symmetry, we only need to prove the case $|S|=1$.

Suppose $S=\{v_0\}$, then note in this case $v_0$ is the only element in $V$ satisfying: there is a increasing sequence $\{u_n\}_{n>0}\subset V$ tending to $v_0$ such that $g(v_n)>0$ for all $n>0$. By this and $f^*g=dg$ we easily see $\fb v_0=v_0$. 

We now discuss different cases. 

If $v_0$ is an endpoint, then as $v^j_1\ge v_0$, we see $v^j_1=v_0$ for all $j\in \mathbb Z$, thus $C$ is fixed by $f$.

If $v_0$ is not an end point, thus it must be divisorial or irrational, then we conclude by \paperref{Lemma}{fixed point lemma} and \paperref{Lemma}{irrational fixed point lemma}.
\end{proof}

For any $X\in\mc$ and any divisor $D\in N(X)$, we can
naturally define $D(v)$ for any $v\in V\cup V'$ as
follows. If $D$ is integral, denote $\varphi$ a local
equation of $D$ at the center of $v$ on $X$, then
define $D(v):=v(\varphi)$. We extend this definition
to $\mathbb R$-divisors by linearity.

\begin{lemma}\label{approximation of theta}
For any $v\in W(\theta)$, $v'\in W'(\theta)$,
$\varepsilon>0$ and $X_0\in\mc$, we can find a model
$X\in\mc$ dominating $X_0$ such that
$$
\theta_X(v)<\varepsilon,\qquad
\theta_X(v')<\varepsilon.
$$
\end{lemma}

\begin{proof}
By symmetry, we only give the construction for $v$.

If $v$ is divisorial, take a model $X$ dominating
$X_0$ on which $v=v_E$ for some prime $E$, then
$$
\theta_X(v)=b_E^{-1}\theta(E)=g(v)=0.
$$

Now suppose $v$ is non-divisorial. By successively
blowing up the center of $v$, and by the continuity
of $g$ at $v$, we can find a model $X$ dominating
$X_0$ such that the center of $v$ does not lie on
the strict transform of $L_2$, and for any irreducible
component $E$ of the fiber over $0$ containing the
center of $v$, we have
$$
g(v_E)<\varepsilon.
$$

Denote $E_1,\cdots,E_s$ the irreducible components
of the fiber over $0$ containing the center of $v$
on $X$, where $s=1$ or $2$, and $z_i$ the local
equation of $E_i$ at the center of $v$.

As $v(x)=1$, we have
$$
\sum_{i=1}^s b_{E_i}v(z_i)=1.
$$
Thus by \paperref{Proposition}{converge proposition 1},
we see
$$
\begin{aligned}
\theta_X(v)
&=\sum_{i=1}^s\theta(E_i)v(z_i)\\
&=\sum_{i=1}^s b_{E_i}g(v_{E_i})v(z_i)\\
&<\varepsilon\sum_{i=1}^s b_{E_i}v(z_i)\\
&=\varepsilon.
\end{aligned}
$$

Applying the same argument to $v'$ by blowing up
points over $L_1$, we conclude the proof.
\end{proof}

\begin{proposition}\label{common function proposition}
If $|S|>1$ or $|S'|>1$, then for any $v\in W(\theta)$
and $v'\in W'(\theta)$, we can find a nonzero function
$h\in\c[x,x^{-1},y]$ such that $v(h)>0$ and $v'(h)>0$.
\end{proposition}

\begin{proof}
By symmetry, we may assume $|S|>1$.

We first find a model $X_0\in\mc$ and an effective
divisor $T\in N(X_0)$ such that
$$
T(v)=T(v')=0,\qquad (\theta_{X_0}.T)>0.
$$

As $|S|>1$, we can find $e\in S$ such that
$e\not\leq v$. Denote $w=v\wedge e$, then $w<e$.
By the minimality of $e$, we see
$$
g(w)>0,\qquad g(e)=0.
$$
Thus by the continuity of $g$, we can find two
divisorial valuations $a_0,b_0\in(w,e)$ satisfying
$a_0<b_0$ and $g(a_0)>g(b_0)$.

Take a model $X_0\in\mc$ obtained by a series of
point blow-ups over $F$ on which both $a_0$ and
$b_0$ appear. Denote $F_0$ the total transform of
$F$ on $X_0$, and write
$$
F_0=\sum_i b_iE_i,
$$
where $b_i=\ord_{E_i}(x)$.

Identifying each vertex of the dual graph of $F_0$
with the corresponding divisorial valuation, along
the path from $a_0$ to $b_0$, we can find two
adjacent vertices $a<b$ such that
$$
g(a)>g(b).
$$

Removing the edge joining $a$ and $b$, denote by $I$
the set of vertices in the connected component
containing $b$, and set
$$
T:=\sum_{i\in I}b_iE_i.
$$

As $w<a<b<e$, we see the center of $v$ does not
lie on the support of $T$, and the strict transform
of $L_2$ does not intersect the support of $T$.
Thus $T(v)=T(v')=0$.

Besides, as $(F_0.E_i)=0$ for all $i$, we have
$$
(T.E_a)=b_b,\qquad (T.E_b)=-b_a,\qquad
(T.E_i)=0\quad (i\neq a,b).
$$
Hence $(T^2)=-b_ab_b$, and by
\paperref{Proposition}{converge proposition 1}, we see
$$
\begin{aligned}
(\theta_{X_0}.T)
&=\sum_i\theta(E_i)(E_i.T)\\
&=b_ab_b(g(a)-g(b))\\
&>0.
\end{aligned}
$$

Now take $t>0$ small enough such that
$$
2t(\theta_{X_0}.T)+t^2(T^2)>0,
$$
and take $\varepsilon>0$ small enough satisfying
$$
2t(\theta_{X_0}.T)+t^2(T^2)>4\varepsilon.
$$

By \paperref{Lemma}{approximation of theta}, we can
find a model $\pi:X\to X_0$ such that
$$
\theta_X(v)<\varepsilon,\qquad
\theta_X(v')<\varepsilon.
$$
For brevity, we still denote $\pi^*T$ by $T$.
By the projection formula, we have
$$
(\theta_X.T)=(\theta_{X_0}.T).
$$

Denote $F_0,F_\infty$ the total transforms of $F,L_1$
on $X$ respectively, and $F_c$ a general fiber of
the first projection. Set
$$
A:=\theta_X+tT-\varepsilon(F_0+F_\infty).
$$

By \paperref{Lemma}{decreasing intersection} and
\paperref{Proposition}{theta proposition}, we have
$$
(\theta_X^2)\geq(\theta^2)=0.
$$
As $(\theta_X.F_c)=1$ and
$F_0\sim F_\infty\sim F_c$, we see $(A.F_c)=1$, and
$$
\begin{aligned}
(A^2)
&=(\theta_X^2)+2t(\theta_X.T)+t^2(T^2)
-4\varepsilon\\
&\geq 2t(\theta_{X_0}.T)+t^2(T^2)
-4\varepsilon\\
&>0.
\end{aligned}
$$

Besides, as $T(v)=T(v')=0$, we have
$$
A(v)=\theta_X(v)-\varepsilon<0,\qquad
A(v')=\theta_X(v')-\varepsilon<0.
$$

Perturbing slightly the coefficients of $A$, we may
assume $A$ is a $\mathbb Q$-divisor still satisfying
$$
(A^2)>0,\quad (A.F_c)>0,\quad A(v)<0,\quad A(v')<0.
$$

For any sufficiently large and divisible $k$, as
$F_c$ is nef and $(K_X-kA.F_c)<0$, we see
$h^0(X,K_X-kA)=0$. Thus by Serre duality and
the Riemann--Roch theorem, we have
$$
h^0(X,kA)\geq
\frac{k^2}{2}(A^2)-\frac{k}{2}(K_X.A)
+\chi(\mathcal O_X)>0.
$$

Hence we can find a nonzero rational function $h$
satisfying
$$
\operatorname{div}(h)+kA\geq0.
$$
As $A$ is supported on $X\setminus\ga$, we see
$h\in\c[x,x^{-1},y]$. Besides,
$$
v(h)\geq-kA(v)>0,\qquad
v'(h)\geq-kA(v')>0.
$$
Hence we conclude the proof.
\end{proof}

We denote 
$$J(f)=\{v\in V:\fb^nv\not\to v_{L_2}\text{ as }n\to \infty\},$$ which is clearly a closed set of $V$, hence compact. Besides, by \paperref{Proposition}{theta convergent proposition}, $J(f)\subset W(\theta)$.

By symmetry, denote 
$$J'(f)=\{v\in V':\fb^nv\not\to v_{L_2}\text{ as }n\to \infty\}.$$
Then $J'(f)\subset W'(\theta)$ is also compact.

\begin{proposition}\label{>0 proposition}
We can find finitely many nonzero functions $h_1,\cdots,h_s\in \c[x,x^{-1},y]$, such that for any $(v,v')\in J(f)\times J'(f)$, there exists $h_i$ satisfying $v(h_i)>0$ and $v'(h_i)>0$.
\end{proposition}

\begin{proof}
 By \paperref{Proposition}{common function proposition}, for any point $v\in J(f)\subset W(\theta)$ and $v'\in J'(f)\subset W'(\theta)$, there exists a nonzero function $h_{v,v'}\in \c[x,x^{-1},y]$ such that $v(h_{v,v'})>0$ and $v'(h_{v,v'})>0$. Denote 
 $$U_{v,v'}:=\{(u,u')\in J(f)\times J'(f):u(h_{v,v'})>0 \text { and } u'(h_{v,v'})>0\}.$$
 Then as $(v,v')$ varies in $J(f)\times J'(f)$, $U_{v,v'}$ gives an open cover of $J(f)\times J'(f)$, thus by compactness there exists a finite subcover, and denote them by $U_{v_1,v'_1},\cdots,U_{v_s,v'_s}$. Then $\{h_{v_1,v'_1},\cdots,h_{v_s,v'_s}\}$ gives the desired set of function.
\end{proof}

Now we prove the main result of this section.
\begin{proposition}
    In the case of \paperref{Remark}{reduction remark}, DML property holds.
\end{proposition}

\begin{proof}
   By  \paperref{Remark}{reduction remark}, $v^j_1\in J(f)$ and $v^j_2\in J'(f)$ for all $j\in \mathbb Z$.
    
Pick finitely many nonzero functions $h_1,\cdots,h_s\in \c[x,x^{-1},y]$ as in \paperref{Proposition}{>0 proposition}. Thus for any $j\in \mathbb Z$, we can find $i_j\in \{1,\cdots,s\}$ such that $v^j_1(h_{i_j})>0$ and $v^j_2(h_{i_j})>0$, which implies $h_{i_j}$ vanishes on both $C^j_1$ and $C^j_2$. Thus $h_{i_j}$ has zeros but no poles on $C^j$, we see $h_{i_j}|_{C^j}\equiv 0$, which means the equation of $C^j$ in the coordinate ring $\c[x^{-1},x,y]$ divides $h_{i_j}$. But as the union of factors of all $h_i$s is finite, we see $C$ must be preperiodic.
\end{proof}

\subsection{$d<m$ case}

Recall in \paperref{Remark}{valuation remark} that for any  $v\in V_u$,  we have
$$\fb v(y)=\frac{v_x( a_d)-u+dv(y)}{m}.$$
 As $d<m$, there is a $N'>u$ such that for all $v\in V_{N'}$, $\fb v(y)>v(y)$.

As $V\setminus V_u$ is a compact subset, we see $\{\fb v(y):v\in V\setminus V_u\}$ is bounded below. Otherwise, there exists a sequence  $v_n\in V\setminus V_u$ satisfying $\fb v_n\to -\infty$, thus $\fb v_n\to v_{L_2}$ (since $v_{L_2}$ is the only valuation with value $-\infty$ at $y$). By compactness of $\fb (V\setminus V_u)$, we see $v_{L_2}\in \fb (V\setminus V_u)$, which contradicts to the fact that $v_{L_2}$ is totally invariant.

Let $-M'$ be a lower bound for $\{\fb v(y):v\in V\setminus V_u\}$, and let $M=\max \{M',N'\}$. Then we see  for any $v\in V_M$, and any $v'\in \fb ^{-1}(v)$, $v'(y)<v(y)$.

Pick any $n>M$ and consider the quasi-monomial valuation $v_n:=v_{E_n}\in V$ with respect to $F$ and $L_2$ satisfying $v_n(x)=1$ and $v_n(y)=-n$. As $\fb v_n\wedge v_F(y)=\fb v_n(y)>v_n(y)$, we have $\fb v_n\wedge v_F>v_n$, thus $\fb v_n>v_n$. Thus we conclude by \paperref{Lemma}{fixed point lemma}.

\subsection{$d=m$ and $v_x(a_d)-u\ge0$ case}
As before, note for any $M>u$ and $v\in V_M$, $\fb v(y)=\frac{v_x( a_d)-u}{m}+v(y)$.

If $v_x(a_d)-u>0$, then $\fb$ is still repelling at $v_{L_2}$, we can discuss the same as $d<m$ case.

If $v_x(a_d)-u=0$,  then for any $v\in V_M$, we have $\fb v(y)=v(y)$. Pick any two different positive integers $N_1>N_2>M$, we see $\fb$ restricts to the subtrees $T_{N_1}:=\{v\in V:v(y)=-N_1\}$ and $T_{N_2}:=\{v\in V:v(y)=-N_2\}$. By \cite[\hyperlink{cite.8}{Theorem 4.5}]{8}, on each $T_{N_i}$ we have a fixed point $w_i$. Now consider the point $w_1\wedge w_2=v_{N_1}$, as $\fb$ is order-preserving, and $\fb v(y)=v(y)$ for all $v\in V_M$, we must have $\fb (v_{N_1})=v_{N_1}$, and we conclude by \paperref{Lemma}{fixed point lemma}.

\subsection{$d=m$ and $v_x(a_d)-u<0$ case}
\subsubsection{Reductions by height arguments}
We first use a similar height argument as in \paperref{Section}{reductions by height arguments}, to give reductions in this case.

\begin{lemma}\label{height lemma2}
   If $A_i\in K[x]$ for all $i<d$ (in which case $A_d=\frac{a_d(x)}{x^u}$ with $(a_d,x)=1$), and $C$ passes through $Q=[0,1,1,0]$, then DML property holds.
\end{lemma}

\begin{proof}
By the same argument as the beginning of the proof of \paperref{Lemma}{height lemma}, we can find a place $v$ of $K$ such that $|x_k|_v\to 0$, $P_{k_i}\to Q$ and $|y_{k_i}|_v\to \infty$.

As $a_d(0)\neq 0$, and $x_k\to 0$, we see there are $\delta,M>0$ such that when $k>M$, $|a_d(x_k)|_v>\delta$, $|x_{k}^uA_i(x_{k})|_v<\frac{\delta}{2}$, $|x_{k_i}|_v^{\frac{u}{2}}<\frac{\delta}{2}$ and $|x_{k_i}|<1$. Besides, as $|y_{k_i}|_v\to \infty$, by enlarging $M$ we may assume when $k_i>M$, $|y_{k_i}|>1$. Now pick any $k_i>M$, we have:
$$
\begin{aligned}
    |y_{k_{i}+1}|_v&=\frac{|y_{k_i}|^d_v}{|x_{k_i}|_v^{u}}\left|a_d(x_{k_i})+\sum_{i=0}^{d-1} \frac{x_{k_i}^uA_i(x_{k_i})}{y_{k_i}^{d-i}}\right|_v
\\&>\frac{|y_{k_i}|^d_v}{|x_{k_i}|_v^{u}}\cdot\frac{\delta}{2}
\\&>\frac{|y_{k_i}|^d_v}{|x_{k_i}|_v^{\frac{u}{2}}}
\end{aligned}
$$
Note that $\frac{|y_{k_i}|^d_v}{|x_{k_i}|_v^{\frac{u}{2}}}>|y_{k_i}|_v>1$, so we can continue to iterate and show that for all $k\ge k_i$, $|y_{k+1}|_v>\frac{|y_{k}|^d_v}{|x_{k}|_v^{\frac{u}{2}}}$. 

Now we treat the cases $d>1$ and $d=1$ separatedly. 

First, if $d>1$, then $\lambda=1$, hence $x_{k}=x_0^{d^{k}}$. Taking logarithm on both sides of $|y_{k+1}|_v>\frac{|y_{k}|^d_v}{|x_{k}|_v^{\frac{u}{2}}}$, and denote $Y_k=\log |y_k|_v$ ($k\ge 1$), we see
$$Y_{k+1}>dY_k+cd^k,$$
where $c=-\frac{u\log |x_0|}{2}>0$. Thus
$$\frac{Y_{k+1}}{d^{k+1}}>\frac{Y_k}{d^k}+\frac{c}{d},$$
hence
$$\frac{Y_{k+1}}{d^{k+1}}>\frac{Y_{k_i}}{d^{k_i}}+(k-k_i)\frac{c}{d},$$
and we see
$$Y_{k+1}>{Y_{k_i}}d^{k+1-k_i}+(k-k_i){c}{d^k}.$$

Hence there is $s>0$ such that $\log |y_k|_v=Y_k>skd^k$ for all $k>k_i$, but $\log |x_k|=d^k\log |x_0|$, thus for any $n\in \mathbb Z$, $\lim _{i\to \infty}|y_{k_i}|_v|x_{k_i}|^n_v\to \infty $, which contradicts the algebraicity of $C$ at $Q=[0,1,1,0]$.

Second, if $d=1$, then $x_k=\lambda^kx_0$, and $|\lambda|_v<1$. For all $k\ge k_i$, 
$$|y_{k+1}|_v>\frac{|y_{k}|^d_v}{|x_{k}|_v^{\frac{u}{2}}}>|y_{k}|^d_v.$$
Thus there is $s>0$ such that $\log |y_k|_v>sd^k$ for all $k> k_i$, but $\log |x_k|=k\log |\lambda|_v+\log |x_0|_v$, thus for any $n\in \mathbb Z$, $\lim _{i\to \infty}|y_{k_i}|_v|x_{k_i}|^n_v\to \infty $, which contradicts the algebraicity of $C$ at $Q=[0,1,1,0]$.
\end{proof}

Then we can prove the following lemma.

\begin{lemma}
   If $\fb^n v_1\to v_{L_2}$ as $n\to \infty$, then DML property holds.
\end{lemma}

\begin{proof}
Same as the claim in the proof of \paperref{Lemma}{convergent lemma}, we give the following claim. Since the proof is the same, we omit it.

\textbf{Claim}:For any $r\in \mathbb N_+$,  we can find $N'>0$ such that for all $n>N'$, in the coordinate $(x,z=x^ry)$, $f^n(C)$ still passes through $Q=[0,1,1,0]$. 

Recall in the \paperref{Remark}{coordinate transformation} that if we replace $y$ by $x^ry$ for some $r\in \mathbb Z$, then in the new  coordinate, we have
$$f(x,y)=(\lambda x^d,x^{dr}G(x,x^{-r}y)).$$
So we can choose $r$ large enough such that in the coordinate replacing $y$ by $x^ry$, $A_i\in K[x]$ for all $i<d$, thus $A_d=\frac{a_d(x)}{x^u}$ with $(a_d,x)=1$. By the claim we can replace $C$ by $f^n(C)$ for some large $n$ to assume $C$ still passes $Q$ in the new coordinate. Thus we conclude the proof by \paperref{Lemma}{height lemma2}.

\end{proof}

The same as the argument above \paperref{Remark}{reduction remark}, we give the following remark.

\begin{remark}\label{reduction remark2}
In $d=m$ and $v_x(a_d)-u<0$ case, we only need to prove DML property under the following assumptions.
\begin{itemize}
    \item For all $j\in \mathbb Z$, $C^j_2$ lies on $L_1\setminus L_2$.
    \item For all $j\in \mathbb Z$, $C^j_1$ lies on $Q=[0,1,1,0]$, and $\fb ^nv^j_1$ does not converge to $v_{L_2}$. 
\end{itemize}
\end{remark}

\subsubsection{Rest of the proof: skewness argument}
In this section, we consider the $\gamma_2$ order on $V$.

\begin{proposition}\label{prop:final-dml}
In the case of \paperref{Remark}{reduction remark2}, the DML property holds.
\end{proposition}

\begin{proof}
Set $\delta:=u-v_x(a_d)>0$. Since $m=d$, by
\paperref{Remark}{valuation remark}, we have
\[
\fb v(y)=v(y)-\frac{\delta}{d}
\]
for any $v\in V_u$. Hence $V_u$ is an attracting neighbourhood
of $v_{L_2}$. By \paperref{Remark}{reduction remark2}, we have
\[
\fb^n v^j_1(y)\geq -u
\]
for all $j\in\mathbb Z$ and $n\geq 0$. In particular,
\[
\frac{(C^j_1.L_2)}{(C^j_1.F)}
=-v^j_1(y)\leq u.
\]

Write $f^n=(H^{(n)},G^{(n)})$ and denote by $B_n$ the leading
coefficient of $G^{(n)}$ with respect to $y$.
As $\deg_y G^{(n)}=d^n$, we have
\[
B_0=1,\qquad
B_{n+1}=A_d(H^{(n)})B_n^d.
\]
Since $A_d(x)=a_d(x)/x^u$ and $\ord_x(H^{(n)})=d^n$, we obtain
\[
\ord_x(B_{n+1})
=-\delta d^n+d\ord_x(B_n).
\]
Thus by induction,
\[
\ord_x(G^{(n)})\leq\ord_x(B_n)
=-n\delta d^{n-1}.
\]

Take $M=2u+1$ and choose $N>0$ sufficiently large such that
\[
\frac{N\delta}{d}>M+u.
\]
Denote by $D_1,\cdots,D_k$ the branches of $G^{(N)}=0$ on $F$,
counted with multiplicities, by $w_i$ the curve valuation
determined by $D_i$, and by $m_i=(D_i.F)$.

Then by \paperref{Proposition}{skew prop}, for any $j\geq 0$,
we have
\begin{align*}
-u&\leq \fb^N v^j_1(y)\\
&=d^{-N}v^j_1(G^{(N)})\\
&=d^{-N}\left(\ord_x(G^{(N)})
+\sum_i m_i\alpha(v^j_1\wedge' w_i)
-d^N\alpha(v^j_1\wedge' v_{L_2})\right)\\
&\leq -\frac{N\delta}{d}
+d^{-N}\sum_i m_i\alpha(v^j_1\wedge' w_i).
\end{align*}
Hence
\[
d^{-N}\sum_i m_i\alpha(v^j_1\wedge' w_i)
\geq \frac{N\delta}{d}-u>M.
\]
As $\sum_i m_i=d^N$, we see that for any $j\geq 0$, there
exists $1\leq i\leq k$ such that
\[
\alpha(v^j_1\wedge' w_i)>M.
\]
Thus we can find $0<j_1<j_2$ and $1\leq i\leq k$ such that
\[
\alpha(v^{j_1}_1\wedge' w_i)>M,\qquad
\alpha(v^{j_2}_1\wedge' w_i)>M.
\]
By the tree structure of $V$ under the $\gamma_2$ order,
we have
\begin{align*}
\alpha(v^{j_1}_1\wedge' v^{j_2}_1)
&\geq\min\{\alpha(v^{j_1}_1\wedge' w_i),
\alpha(v^{j_2}_1\wedge' w_i)\}\\
&>M.
\end{align*}

If $C^{j_1}\neq C^{j_2}$, by
\paperref{Proposition}{skew proposition}, we obtain
\begin{align*}
(C^{j_1}.C^{j_2})
&\geq(C^{j_1}_1.C^{j_2}_1)\\
&=(C^{j_1}_1.F)(C^{j_2}_1.F)
\alpha(v^{j_1}_1\wedge' v^{j_2}_1)\\
&>M(C^{j_1}_1.F)(C^{j_2}_1.F)\\
&>2u(C^{j_1}_1.F)(C^{j_2}_1.F)\\
&\geq(C^{j_1}_1.F)(C^{j_2}_1.L_2)
+(C^{j_2}_1.F)(C^{j_1}_1.L_2)\\
&=(C^{j_1}.C^{j_2}),
\end{align*}
where the last equality follows from the fact that
\[
C^{j_i}\sim (C^{j_i}_1.F)L_2+(C^{j_i}_1.L_2)F
\]
on $\pp$ for $i=1,2$, since $C^{j_i}_2$ lies on
$L_1\setminus L_2$.
This is a contradiction. Thus $C^{j_1}=C^{j_2}$, and $C$
is preperiodic. We conclude the proof by
\paperref{Proposition}{equiv DML}.
\end{proof}

\clearpage
\phantomsection
\addcontentsline{toc}{section}{References}
\tolerance=500

\end{document}